\documentclass[11pt,letterpaper]{article}
\usepackage[T1]{fontenc}
\usepackage{lmodern}
\usepackage[letterpaper,textwidth=158mm,top=24mm,bottom=24mm,headheight=15pt,headsep=6mm,footskip=11mm]{geometry}
\usepackage{amsmath,amsthm,amssymb,enumitem,booktabs,pict2e,array,xcolor,needspace}
\usepackage[expansion=false,protrusion=true]{microtype}
\usepackage[unicode=true,bookmarksnumbered=true,bookmarksopen=true,bookmarksopenlevel=1]{hyperref}
\definecolor{link}{HTML}{144C64}
\definecolor{running}{HTML}{394D58}
\hypersetup{colorlinks=true,linkcolor=link,citecolor=link,urlcolor=link,
  pdfauthor={Bing Han},pdftitle={Prescribing the shortest trade in a simple game},
pdfsubject={Extremal combinatorics and Boolean threshold functions},
  pdfkeywords={simple games, trade robustness, threshold functions, affine circuits, determinants}}
\ifdefined\pdfglyphtounicode
  \pdfglyphtounicode{parenleftbig}{0028}
  \pdfglyphtounicode{parenrightbig}{0029}
  \pdfglyphtounicode{parenleftbigg}{0028}
  \pdfglyphtounicode{parenrightbigg}{0029}
  \pdfglyphtounicode{braceleftBigg}{007B}
  \pdfglyphtounicode{summationtext}{2211}
  \pdfglyphtounicode{summationdisplay}{2211}
  \pdfglyphtounicode{producttext}{220F}
  \pdfglyphtounicode{hatwide}{005E}
  \pdfglyphtounicode{radicalbig}{221A}
\fi
\newtheorem{theorem}{Theorem}[section]
\newtheorem{lemma}[theorem]{Lemma}
\newtheorem{proposition}[theorem]{Proposition}
\newtheorem{corollary}[theorem]{Corollary}
\theoremstyle{definition}
\newtheorem{example}[theorem]{Example}

\numberwithin{equation}{section}
\setlist[enumerate]{leftmargin=1.9em,itemsep=2pt,topsep=4pt,partopsep=0pt,parsep=0pt}
\newcommand{\one}{\mathbf{1}}
\newcommand{\B}{\{0,1\}}
\newcommand{\R}{\mathbb{R}}
\newcommand{\Z}{\mathbb{Z}}
\newcommand{\F}{\mathbb{F}}
\newcommand{\tr}{\mathsf{T}}
\newcommand{\cZ}{\mathcal Z}
\newcommand{\cT}{\mathcal T}
\newcommand{\pos}{\mathbb Z_{>0}}
\DeclareMathOperator{\aff}{aff}

\newcommand{\doinum}[1]{\href{https://doi.org/#1}{doi:\nolinkurl{#1}}}
\newcommand{\head}[1]{\par\smallskip\noindent\textbf{#1.}\enspace}
\newcommand{\secref}[1]{Section~\ref{#1}}
\newcommand{\appref}[1]{Appendix~\ref{#1}}

\title{Prescribing the shortest trade in a simple game}
\author{Bing Han}
\date{23 December 2026}
\makeatletter
\def\ps@paper{%
  \def\@oddhead{\normalfont\small\color{running}%
    \textsc{Bing Han}\hfil\textit{Prescribing the shortest trade in a simple game}}%
  \let\@evenhead\@oddhead
  \def\@oddfoot{\hfil\normalfont\small\thepage\hfil}%
  \let\@evenfoot\@oddfoot}
\renewcommand{\maketitle}{%
  \thispagestyle{plain}
  \pdfbookmark[0]{\@title}{title}
  \begingroup\centering
  {\fontsize{17}{21}\selectfont\bfseries \@title\par}
  \vspace{10pt}
  {\large\@author\par}
  \vspace{2pt}
  {\small University of Michigan\enspace\textperiodcentered\enspace
    \href{mailto:binghan@umich.edu}{\texttt{binghan@umich.edu}}\par}
  \vspace{4pt}
  {\small\color{running}\@date\par}
  \endgroup\vspace{13pt}}
\makeatother
\renewenvironment{abstract}{\par\begingroup\small\noindent\textbf{Abstract.}\enspace}{\par\endgroup}
\begin{document}
\maketitle
\begin{abstract}
A trade of length $q$ in a simple game consists of $q$ winning and $q$ losing coalitions, with repetitions allowed, such that each voter appears equally often on both sides. We prove that the minimum number of voters needed to make $q$ the shortest trade length is asymptotic to $2\log q/\log\log q$. Put $\Phi(N)=\frac12 N\log N-N\log 2$. For some absolute constant $C>0$ and all sufficiently large $N$, every integer $q$ with $2\le q\le\exp(\Phi(N)-\sqrt{N}\exp(C\sqrt{\log N}))$ occurs as the shortest trade length of a complete simple game on $N$ voters. For each such pair $(N,q)$ the game can be chosen so that every trade is a positive integer multiple of one primitive trade up to reordering. Thus the largest shortest trade length $f(N)$ among nonweighted simple games satisfies $\log f(N)=\Phi(N)+O(N^{1/2+o(1)})$. We embed a large integer relation in an affine circuit whose affine hull contains no other Boolean points. The increase in length is fixed before we encode the remainder of the target. In the same range, the least absolute coefficient of a single quadratic term in an integral threshold test realizing shortest length $q$ is $2$ for even $q$ and $3$ for odd $q$. Under the additional requirement that every identification of two voters gives a threshold function, we realize intervals of dimensions up to the sharp upper endpoints.
\end{abstract}

\par\medskip
{\small\noindent\textbf{Keywords.}\enspace Simple games, trade robustness, threshold functions, affine circuits, determinants.\par
\noindent\textbf{2020 Mathematics Subject Classification.}\enspace 05B20, 06E30, 91A12.\par}

\section{Introduction}\label{sec:intro}

How many voters are needed in a nonweighted voting game whose shortest trade has prescribed length $q$? A classical construction of Taylor and Zwicker~\cite{magic} uses the $q^2$ cells of a square. Its rows are winning, its columns are losing, and these are the only coalitions that can enter a trade. We prove that $(2+o(1))\log q/\log\log q$ voters are necessary and sufficient. We also bound the additive cost of prescribing the length. The reduction in dimension comes from allowing very different multiplicities while excluding shorter trades on the entire cube.

\head{The parameter}
Write $[N]=\{1,\ldots,N\}$. A simple game is an increasing, nonconstant function $g:\B^N\to\B$. We identify a coalition with its incidence vector and call $x$ winning if $g(x)=1$ and losing otherwise. The game is \emph{weighted} if some $w\in\R_{\ge0}^N$ and $t\in\R$ satisfy $g(x)=1$ exactly when $w\cdot x\ge t$. A \emph{trade of length $q$} is an equality
\begin{equation}\label{eq:trade}
                 \sum_{j=1}^q x_j=\sum_{j=1}^q y_j,
       \qquad g(x_j)=1,\qquad g(y_j)=0 .
\end{equation}
Both lists may have repetitions. Taking the inner product with $w$ shows that no weighted game admits a trade. The converse is the trade criterion of Taylor and Zwicker~\cite{tz}, equivalent to the earlier asummability criterion of Elgot and Chow in threshold logic~\cite{chow,elgot,ffk}. We recall a proof below.

Let $\cT(g)$ be the set of positive trade lengths of $g$. For a nonweighted game put $\tau(g)=\min\cT(g)$. We study the extremum $f$ of Gvozdeva and Slinko~\cite{gs} and the inverse problem $\rho$ given by
\[
   f(N)=\max_{g}\tau(g),
   \qquad
   \rho(q)=\min\{N:\text{some simple game on $N$ voters has }\tau(g)=q\},
\]
where the maximum is over nonweighted simple games on $N$ voters. We use $N\ge4$ and integers $q\ge2$. Logarithms are natural. Set
\[
       \Phi(x)=\tfrac12 x\log x-x\log 2,\qquad
       \Phi(X(q))=\log q,\qquad X(q)\ge4.
\]
The function $\Phi$ is strictly increasing on $[4,\infty)$. The normalization comes from the determinant bound for binary matrices.

A game is \emph{complete} if its voters admit a total preorder such that replacing a member of a winning coalition by an absent voter of at least the same rank preserves the win.

For a constant $C>0$ write
\[
               E_C(x)=\sqrt x\exp(C\sqrt{\log x}).
\]
Thus $E_C(x)=o(x^{1/2+\varepsilon})$ for every fixed $\varepsilon>0$.

\begin{theorem}[Prescribed lengths]\label{thm:main}
There is an absolute $C>0$ such that for all sufficiently large $N$ and every integer
\begin{equation}\label{eq:range}
                2\le q\le \exp\bigl(\Phi(N)-E_C(N)\bigr),
\end{equation}
there is a complete simple game $g$ on $N$ voters with
\[
                           \cT(g)=q\pos .
\]
For a single primitive integer vector $\lambda$ indexed by coalitions, the signed multiplicity vectors of all trades are precisely $k\lambda$ with $k\in\pos$. Changing the outcome of just one coalition can make $g$ weighted. Every restriction obtained by fixing at least one voter is a threshold function.
\end{theorem}

We take $C$ large enough for all the results below. The signed multiplicity of a coalition counts its winning occurrences minus its losing occurrences. An integer vector is primitive if its entries have greatest common divisor one. We allow constant threshold functions on restrictions.

\begin{corollary}[Extremal and inverse forms]\label{cor:main}
For sufficiently large $N$ and $q$, respectively,
\begin{align}
       \Phi(N)-E_C(N)&\le\log f(N)\le\Phi(N)+O(\log N),\label{eq:F}\\
       X(q)-O(1)&\le \rho(q)\le X(q)+E_C(X(q)).\label{eq:rho}
\end{align}
In particular $\rho(q)\sim 2\log q/\log\log q$. The inverse bounds also hold with completeness, thresholdness after identifying any two voters and thresholdness after fixing any one voter required simultaneously.
\end{corollary}

A different obstruction appears if one requires the game to become threshold after \emph{identifying} any two inputs, that is, setting them equal and treating the pair as one input. When $q$ is fixed, the number of voters is now bounded above as well as below.

\begin{theorem}[Identification of voters]\label{thm:id}
Put $H(q)=\binom{2q}{q}$. If $\tau(g)=q$ and identifying any two distinct voters gives a threshold function, then $N\le H(q)$. If fixing any one voter must also give a threshold function, then $N\le H(q)-2$.

Conversely, assume $N\le H(q)$ for identification alone, or $N\le H(q)-2$ for identification and fixing. A game with $\tau(g)=q$ satisfying the chosen requirements exists in either of the following ranges.
\begin{enumerate}[label=\textup{(\roman*)}]
\item $N\ge q^2$ for $q=2,3$, or $N\ge 2q+1$ for $q\ge4$,
\item $N$ sufficiently large, $q$ in~\eqref{eq:range}, and $N\le H(q)$ or $N\le H(q)-2$, respectively.
\end{enumerate}
In both cases the length set can be $q\pos$ and the game can be complete for $q>2$.
\end{theorem}

\Needspace{5\baselineskip}
For example, in the class with both requirements the smallest possible minimum length for all large $N$ is the first integer $q$ with $H(q)\ge N+2$. By Stirling's formula it is
$\frac12\log_2 N+\frac14\log_2\log_2 N+O(1)$.
The largest minimum still satisfies~\eqref{eq:F}. Theorem~\ref{thm:id} realizes every integer between this lower endpoint and the endpoint in~\eqref{eq:range}.

We can also restrict the form of the function itself. Consider one quadratic term added to an integer threshold test,
\begin{equation}\label{eq:gate}
            g(x)=\one_{\{w\cdot x+c x_i x_j\ge t\}},\qquad
       w\in\Z^N,\quad c,t\in\Z,\quad i\ne j .
\end{equation}
Integrality fixes the unit in which the size of the extra coefficient is measured.

For real coefficients let $\eta$ denote the minimum winning score minus the maximum losing score, using the left side of the threshold comparison in~\eqref{eq:gate}. Normalizing by $\eta$ gives a quantity independent of the unit of measurement.

\begin{theorem}[One quadratic term]\label{thm:gate}
For all sufficiently large $N$ and each $q$ in~\eqref{eq:range}, minimize over simple games with shortest length $q$ and their representations of the indicated kind. Then
\[
  \min_{\rm integral}|c|=
   \begin{cases}2 & \text{for even }q,\\ 3 & \text{for odd }q,\end{cases}
  \qquad
  \min_{\rm real}\frac{|c|}{\eta}=\frac{q}{\lfloor q/2\rfloor}.
\]
Both optima can be realized on the same game and the same variable pair, with positive linear coefficients and all the properties of Theorem~\ref{thm:main}. If $N\le H(q)-2$ one may also require thresholdness after identifying any two voters. In every integral representation with $|c|=2$, all trades have even length.
\end{theorem}

The representations attaining the two minima may differ. For odd $q\ge5$, an integral score attaining the optimal ratio would have $q\mid c$, since $\eta$ is then integral and $\gcd(q,\lfloor q/2\rfloor)=1$.

\subsection{Prior work and the dimension cost}\label{sec:prior}

Taylor and Zwicker~\cite{magic} constructed games on $q^2$ voters with length set $q\pos$. Gvozdeva and Slinko~\cite[Introduction and Theorem 2]{gs} call this family Gabelman's games and credit Gabelman with early examples. Couceiro, Lehtonen and Sch\"olzel~\cite[Section 4]{cls} analyzed this family under identification of variables. In particular the games for $q\ge3$ are minimally non-threshold in that order. A linear upper bound for the inverse parameter already follows from Gvozdeva and Slinko~\cite[Theorem~5 and Corollary~3]{gs}. Taking their parameter $n=q+1$ gives $\rho(q)\le 2q+1$ for $q\ge4$. Blanco~\cite[Theorem~1]{blanco} also allows repetitions in the definition and produces a witness with all coalitions distinct on each side. In our construction the multiplicities can be large. Counting the admissible columns in the constraint of Couceiro et al.~\cite[Lemma~2.3]{cls} gives the upper bounds in Theorem~\ref{thm:id}. Both endpoints are implicit in the majority construction of Moss and Pedersen~\cite[Theorem~7.1]{mp}. Our extension argument in \secref{sec:id} fills the intervals up to these endpoints, even in the range where the shortest trade is much longer than the number of voters.

Gvozdeva and Slinko~\cite[Sections 5--6]{gs} gave a linear lower bound for $f(N)$ and a determinant upper bound. Gvozdeva~\cite[Section 3.7]{thesis} asked for a narrowing of the gap. Kawana and Matsui~\cite{km} bounded $f(N)$ by the maximum absolute determinant of a binary matrix of order $N+1$. This implies the upper bound in~\eqref{eq:F}.

He~\cite[Theorem 1]{he} recently proved that $f(8s+4)\ge2\chi(s)$ for large $s$, where $\chi(s)$ is the largest absolute entry in the inverse of any nonsingular binary matrix of order $s$. Together with the estimate of Alon and V\~u~\cite{av} and the fact that one may add voters ignored by the game, this gives
\[
          \frac1{16}\le \liminf_{N\to\infty}\frac{\log f(N)}{N\log N}
           \le\limsup_{N\to\infty}\frac{\log f(N)}{N\log N}\le\frac12.
\]
The dimension factor is decisive. Using one relation of logarithmic size $(\tfrac12+o(1))s\log s$ at a cost of $cs+o(s)$ voters gives only $1/(2c)$ in this normalization.

He~\cite[Theorem 2]{he} obtains the coefficient $1/2$ for \emph{potent} trades, which must contain the grand coalition as a winner and the empty coalition as a loser. Under the rule in that proof~\cite[p.~6]{he}, the old profiles $u$ and $\bar u$ have equal score. Each of two new groups has six voters of the same weight. Thus $(u,4,2)$ and its complement $(\bar u,2,4)$ both meet the quota with equality and win, whereas $(u,3,3)$ and $(\bar u,3,3)$ are precisely the two losing profiles at equality. Each complementary pair covers every voter once, giving an ordinary trade of length two.

The determinant scale also occurs for threshold weights~\cite{av,hastad}, indecomposable regular multihypergraphs~\cite[Section~3.5]{av} and long irreducible zero-sum sequences~\cite{kow}. Indecomposability rules out proper submultisets of the given witness. A shorter trade could use different coalitions altogether. We use a matrix of Okechukwu~\cite[Section~3.1]{oke} to obtain a large primitive relation with a unit entry. A large inverse entry alone does not settle the problem. We need to exclude unwanted points of the cube and to recover each row with few extra coordinates. The tests in \secref{sec:recognition} use the rank-one block structure that also arises in Amano's sign-rank bound~\cite{amano}. We couple the resulting equations to paired auxiliary rows following the construction of He~\cite[Proposition~1]{he}.

Shitov~\cite[Theorem~1]{shitov} prescribes binary determinants up to $\exp(\frac12 n\log n-7n\log\log n)$ in order $n$ for large $n$. Prajapati~\cite[Theorem~5.2]{praj} realizes each integer determinant $m\ge2$ in order at most $X(m)+O(X(m)^{0.525})$ and simultaneously obtains a nonnegative solution with least denominator $m$. We adapt his rounding argument~\cite[Lemma~5.1]{praj}. For trades we must also exclude shorter relations involving any of the other points of the cube. In the two-budget problem of \secref{sec:shared}, the rows must in addition exhaust a single price level.

The obstruction to using a large relation directly is already visible on a short list. For example, on a partial table let the $k$ singletons win and let $\varnothing$ and $[k]$ lose, with $k\ge3$. The first trade among those points has length $k$, since each singleton must occur as often as the full set. Yet every completion contains a trade of length two. Otherwise any two disjoint winners would have winning union, by comparing them with their union and $\varnothing$. Iterating gives a contradiction. The example admits a monotone version by embedding $x\mapsto(x,\one-x)$ and taking the upward closure of the specified wins. Every monotone completion restricts on this embedded cube to a completion of the original table, and the extra coordinates preserve the equality of incidences.

\subsection{Plan of the proof}

Table~\ref{tab:key} collects the notation. Lemma~\ref{lem:expose} reduces the problem to a set of Boolean points with a unique primitive affine relation up to sign and no other Boolean points in its affine hull. Proposition~\ref{prop:table} gives a large relation and a short system of equations describing its rows. Proposition~\ref{prop:lift} uses the system to exclude all unwanted points while preserving the original multiplicities. The increase in length is fixed before the subsets encoding the remainder are chosen. This order of choices lets us attain the target exactly in \secref{sec:targets}. In \secref{sec:gate} a unit entry makes the optimal normalized coefficient attainable even at odd lengths. For a fixed variable pair we give an integer criterion in terms of the multiplicities when the augmented table retains its rank modulo every prime. Section~\ref{sec:shared} asks a more restrictive question. How long can the shortest trade be if deleting the quadratic term changes the verdict on only one input?

Section~\ref{sec:box} deduces a consequence for minimal sign sequences in a box. Appendix~\ref{sec:short} gives an independent elementary proof of the leading coefficient in the trade problem. Appendix~\ref{sec:checks} describes the finite checks. Only the proof of $\rho(5)\ge10$ in \appref{sec:five} requires a computer. Appendix~\ref{sec:orders} supplies the needed Hadamard orders by elementary means.

\begin{table}[htbp]
\centering\small
\caption{Notation for the construction of a trade of length $q$.}
\label{tab:key}
\renewcommand{\arraystretch}{1.12}
\begin{tabular}{@{}lp{.65\linewidth}@{}}
\toprule
Symbols & Meaning\\
\midrule
$N,\ n,\ m$ & Voters, base coordinates and number of ordinary rows\\
$\lambda,\ S,\ o$ & Primitive row relation, its positive mass and an index with $|\lambda_o|=1$\\
$H(q),\ \mathcal U,\ \kappa$ & Central binomial coefficient, Hadamard matrix and coefficient bound for the auxiliary system\\
$\mathsf{K}_x,\ \mathsf{k}_a,\ \mathsf{K}_{\xi}$ & Coefficients of the input, marker and auxiliary bits in~\eqref{eq:lookup}\\
$k,\ h,\ \ell,\ J$ & Size bound, bit width, list size and number of copies of the shift $\Lambda$ in Section~\ref{sec:encoding}\\
$R,\ T,\ w$ & Ternary equations, observation map and the positive solution with $Rw=0$, $Tw=z^*$\\
$L(V),\ L_0,\ B$ & Circuit length, length fixed before the data and rounding offset $n+2$\\
\bottomrule
\end{tabular}
\end{table}

\section{Trades from affine circuits}\label{sec:expose}

\subsection{The determinant bound}

We include the upper bound to specify the length convention. A real linear separator of the winning and losing coalitions of an increasing function can always be made nonnegative. Indeed, a variable that can change the outcome from zero to one must have a positive coefficient. The remaining variables do not affect the function. Setting their coefficients to zero preserves separation.

If there is no separator, the convex hulls of the two classes intersect. Choose an equality of convex combinations with minimum total support $s$, and form the matrix with the $s$ selected rows $(1,x)$. Its space of row relations is one-dimensional. Otherwise a perturbation by an independent relation, up to the first vanishing coefficient, would preserve the weak signs and leave a nonzero relation on fewer rows. Renormalizing would contradict minimality. In particular $s\le N+2$.

Choose $s-1$ independent columns including the first. Their signed row cofactors give, up to sign, a positive integer multiple of the primitive relation. Its positive and negative parts yield a trade. This proves the criterion. Appending the indicator of the winning side, we obtain a square matrix whose absolute determinant is at least that trade length, by expansion in the last column. Replace every column $c$ other than the first by $\one-2c$. Hadamard's inequality gives the bound of Kawana and Matsui~\cite[Theorems 2.2--2.3]{km} at the scale needed here,
\begin{equation}\label{eq:det}
            f(N)\ \le\ \max_{s\le N+2}\frac{s^{s/2}}{2^{s-1}}
               \ =\ \exp\bigl(\Phi(N)+O(\log N)\bigr).
\end{equation}
For the binary determinant formulation, start with the square matrix before the replacement. Subtract its first row from each other row and expand in the constant column. Each remaining column has entries in $\{0,1\}$ or $\{0,-1\}$. Changing column signs and adjoining an identity block gives a binary matrix of order $N+1$ with the same absolute determinant. This upper bound involves at most $N+2$ different coalitions. It is the multiplicities in~\eqref{eq:trade} that can be very large.

\subsection{Exposing the circuit}

For a finite $V\subseteq\B^d$, a row relation means a vector $\lambda$ satisfying
\[
           \sum_{v\in V}\lambda_v=0,\qquad
           \sum_{v\in V}\lambda_v v=0 .
\]
An \emph{affine circuit} has a one-dimensional space of such relations, generated by a vector with no zero entry. We call it \emph{closed} if
\begin{equation}\label{eq:closed}
                         \aff(V)\cap\B^d=V.
\end{equation}
Use the primitive integer generator $\lambda$, unique up to sign, and put $L(V)=\sum_{\lambda_v>0}\lambda_v=\|\lambda\|_1/2$. An equality test whose level in the cube is $V$ is an exact threshold function in the terminology of Babai et al.~\cite{bhps}. Theorem~6 of Babai et al.~\cite{bhps} already gives an integral equation for a subspace intersected with the cube. Homogenizing with a leading one gives the affine version. We need positive coefficients and control of the relation on that level. A column on $V$ is an affine function of the points if and only if it is orthogonal to $\lambda$. This follows by taking the column span of the matrix with rows $(1,v)$.

A related construction in comparative probability orders isolates a positive dependence by controlling the ternary vectors in its span~\cite[Theorems~1 and~3 of the author version]{cs}. In that setting He~\cite[Theorem~1 and Lemma~1]{heorder} shows that the logarithm of the worst first cancellation length on $n$ atoms is $\Theta(n\log n)$. Here the points to be isolated are Boolean coalitions on one affine level.

\begin{lemma}[Exposure]\label{lem:expose}
Suppose $V$ is a closed affine circuit. If $|V|>4$, then after possibly complementing coordinates there is a positive rational vector $w$ and a number $t$ such that
\begin{equation}\label{eq:weak}
                     V=\{x\in\B^d:w\cdot x=t\}.
\end{equation}
The same conclusion holds for any size if each variable occurs with nonzero coefficient in some affine equation valid on $V$.

Given~\eqref{eq:weak}, label the points at equality by the signs of $\lambda$, with positive entries winning. Above the level declare wins and below it declare losses. The resulting simple game has length set $L(V)\pos$. Its trades have signed counts precisely $k\lambda$ for $k\in\pos$. Changing the verdict at any one point of $V$ gives a weighted game.
\end{lemma}
\begin{proof}
If one coordinate occurs in no equation of the affine hull, closure pairs every point with its flip at that coordinate. For three pairs $(p_i^0,p_i^1)$ all differences $p_i^1-p_i^0$ are the same unit vector. Equating the first difference with the second and with the third gives two independent relations, since the three pairs are disjoint. Thus $|V|>4$ rules this out.

We use a deterministic radix choice in place of the random linear combination in~\cite[Theorem~6]{bhps}. Take a basis $F_0,\ldots,F_{a-1}$ of affine forms vanishing on $V$ and clear denominators. Choose an integer $b_*$ greater than the sum of absolute coefficients, including the constant, of each form separately. Use
\[
                          F=\sum_{i=0}^{a-1}b_*^i F_i .
\]
At a Boolean point the first nonzero value of $F_i$ cannot cancel, by reduction modulo $b_*$ after division by $b_*^i$. Thus the zeros of $F$ in the cube are exactly $V$ by closure. The same argument for each coefficient shows that every variable occurs. Complement every variable with negative coefficient, adjusting the constant. Coordinate complementation preserves the relations and closure. We obtain~\eqref{eq:weak}. When a positive equation is already valid on the list, clear denominators and add a sufficiently large multiple of it to $F$. This keeps the given orientation and still excludes all unlisted Boolean points. In dimension $d$, choosing a basis by minors of the augmented Boolean table uses $O(d\log d)$ bits per coefficient by Hadamard's inequality. The radix construction without a prescribed orientation therefore uses $O(d^2\log d)$ bits per coefficient.

The positive weights ensure monotonicity regardless of the tie labels. In a trade, the sum of $w\cdot x-t$ on winners plus the sum of $t-w\cdot y$ on losers vanishes. Every term is nonnegative, so all occurrences are tied. Their signed counts give an integer relation, hence a positive integer multiple of $\lambda$ by primitivity and the labels. Conversely, each such multiple is a trade. Changing just one tie label prevents both orientations of the unique relation. The criterion gives weightedness.
\end{proof}

Two consequences will be useful. Any face of the cube missing a point of $V$ has threshold labels, by changing that omitted verdict before restricting. The same holds on $x_i=x_j$ if the two columns differ somewhere on $V$, since identifying inputs adds their weights. Also, every game with no two-trade is complete. Otherwise two voters admit opposite strict comparisons on two backgrounds, giving a two-trade. More explicitly, the relation $i\succeq j$ saying that $i$ can always replace $j$ is transitive. Given $i\succeq j\succeq k$, replace $k$ by $j$ and then $j$ by $i$ when the background omits $j$. If it contains $j$, replace $j$ by $i$ first and then $k$ by $j$.

\subsection{A product of two binary functions}\label{sec:product}

An \emph{affine bit} is an affine function taking only the values zero and one on the specified rows. For two such bits $X,Y$ on an oriented circuit define
\[
                 \Delta_V(X,Y)=\sum_{v\in V}\lambda_v X(v)Y(v).
\]
An affine bit by itself has signed sum zero. The product need not. We use the standard binary product inequalities $z\le X$, $z\le Y$, $z\ge X+Y-1$ and $z\ge0$ \cite{gw,mallach}. To work with affine equations alone, we require the following four coordinates to be Boolean
\begin{equation}\label{eq:product}
                    z,\qquad X-z,\qquad Y-z,\qquad X+Y-z .
\end{equation}
Requiring these expressions to be bits is equivalent to $z=XY$ when $X,Y$ are bits. The middle two are upper-bound slacks and the last is one minus the slack in $z\ge X+Y-1$. We impose all three by affine equations. Thus completion is unique, and balancing the four columns imposes exactly the extra condition of balancing $z$.

\begin{lemma}[Joining circuits]\label{lem:join}
Let $V,W$ be closed circuits satisfying~\eqref{eq:weak}, allowing coordinate complements. Suppose two affine bits on $V$ have product sum $s\ne0$, and two on $W$ have product sum $-1$. There is a closed circuit on $d(V)+d(W)+5$ coordinates, with primitive relation $(\lambda^V,s\lambda^W)$ and length
\[
                            L(V)+|s|\,L(W).
\]
Here $d$ denotes ambient dimension. Affine bits from either side extend by zero on the other, and two prescribed affine bits, one on each side, combine to a single affine bit.
\end{lemma}
\begin{proof}
A product sum of $+1$ on $W$ can be made $-1$ by reversing its relation. Orient the coordinates for positive exposing equations. Place the rows at $(1,v,0)$ and $(0,0,w)$, using the first coordinate $b$ as a marker. Multiply the constant terms of the two equations by $b$ and $1-b$, respectively. Positivity forces the inactive coordinates to be zero, so the indicated rows are the only Boolean solutions. The same treatment of constants extends affine functions by zero.

Combine the first bits on the two sides, and likewise the second bits. Add~\eqref{eq:product} for this pair. The resulting list is closed, being exactly the Boolean solution set of affine equations. Before adding the four columns any relation consists of multiples $\alpha\lambda^V,\beta\lambda^W$ on the two sides, by balance of $b$ and the constant column. The new condition is $\alpha s-\beta=0$. The displayed generator is primitive on account of its restriction to $V$. Every coefficient is nonzero.
\end{proof}

\section{A large relation with a short description}\label{sec:table}

We need a large primitive relation together with a short description of its rows. Allowing one new coordinate for every row could double the dimension. Our construction checks many blocks with one equation, using the order of the blocks to recover them one at a time.

Throughout Sections~\ref{sec:table}--\ref{sec:targets}, a bound of the form
\[
                     \sqrt n\,\exp(O(\sqrt{\log n}))
\]
allows multiplication by any fixed power of $\log n$, by increasing the absolute constant in the exponent. We count variables and equations. A linear equation may be dense.

\begin{proposition}[Binary input]\label{prop:table}
For each sufficiently large real $Y$ there is an integer $n\le Y$ with $Y-n\le\sqrt Y\exp(O(\sqrt{\log Y}))$ and a list of $m\le n+2$ distinct words $v_i\in\B^n$ with the following properties.
\begin{enumerate}[label=\textup{(\roman*)}]
\item The equations
\begin{equation}\label{eq:original}
               \sum_i u_i=0,\qquad \sum_i u_i v_i=0
\end{equation}
have a one-dimensional solution space. Its primitive integer generator $\lambda$ has no zero entry and $|\lambda_o|=1$ for some $o$. With $S=\sum_{\lambda_i>0}\lambda_i$,
\begin{equation}\label{eq:rawsize}
  \Phi(n)-O(\sqrt n\log n)\le\log S\le\Phi(n)+O(\log n).
\end{equation}
\item Fix $b_0=O(\log n)$. For arbitrary $I_1,\ldots,I_{b_0}\subseteq[m]$ there is a homogeneous integer system
\begin{equation}\label{eq:lookup}
                   \mathsf{K}_x x+\mathsf{k}_a a+\mathsf{K}_{\xi}\xi=0,\qquad \xi\le a\one
\end{equation}
on bits $x\in\B^n$, a marker $a$ and auxiliary bits $\xi$. Its solutions are zero and one point $(v_i,1,\xi_i)$ for each $i$. The coordinates of $\xi_i$ include
\[
       G_i=\one_{\{\lambda_i>0\}},\qquad
       \one_{\{i=o\}},\qquad \one_{\{i\in I_j\}}\quad(1\le j\le b_0).
\]
Each of the two counts, auxiliary bits and equations, is bounded by $\sqrt n\,\allowbreak\exp(O(\sqrt{\log n}))$. These counts, the positions of the indicated bits and a polynomial bound on all coefficients can be fixed before the sets $I_j$ are known.
\end{enumerate}
\end{proposition}

\subsection{A shift along a tour}

Write $r_*=\sqrt Y-1$. Take a real Hadamard matrix $\mathcal{U}$ of order $r$ with
\[
                       0\le r_*-r\le\exp(O(\sqrt{\log r_*})).
\]
Appendix~\ref{sec:orders} gives an elementary proof using the polynomial matrices of Kolpakov~\cite{kol}. His stronger Corollary~2 even gives $r_*-r=O(\log r_*)$, by starting at $r_*-\log r_*$. Normalize the first row and column of the matrix $\mathcal{U}$ to be all ones. We index both from zero. Put $n=r^2+r$ and $s=r(r-1)$.

We use the binary case of Okechukwu's matrix~\cite[Section~3.1, (3.1)]{oke}. We include the details to specify the row structure needed below. On the $r$ groups $0,\ldots,r-1$ take an Euler tour traversing each directed edge between distinct groups once. At each group $v$ bijectively label the departures $v\to g$ by noninitial columns of $\mathcal{U}$, writing $\pi_v(g)$ for the column index. For the $i$th edge, $0\le i<s$, embed its sign column in the departing group among $r$ groups of $r$ coordinates, with zeros elsewhere. Call the vector $h_i$ and the sign column $\widehat h_i$.

Start $A_*$ at the identity of order $r^2$. For each edge $v\to g$ except the last, replace block $(g,v)$ by
\begin{equation}\label{eq:shiftblock}
                   (J-\widehat h_{i+1}\widehat h_i^\tr)/2 ,
\end{equation}
where $J$ is the all-ones matrix. The last edge $v_0\to g_0$ leaves a zero block. Let $E$ repeat a group value throughout its group and let $F$ read the first coordinate in each group. Set
\[
      A=\begin{pmatrix}A_*&E\\ F&0\end{pmatrix}.
\]
In the basis of the $h_i$, group constants and last $r$ coordinates it has form
\[
 \begin{pmatrix} I-(r/2)U&0&0\\ 0&Q&I\\ *&I&0\end{pmatrix},
 \qquad Uh_i=h_{i+1}\ (i<s-1),\qquad Uh_{s-1}=0.
\]
Indeed noninitial Hadamard columns have sum zero, are orthogonal with squared norm $r$, and $FE=I$. Thus $|\det A|=1$. We specify a large inverse row. In the departing group $v_0$ of the last edge choose a coordinate $j$ where $h_{s-1}(j)=-1$. Write
\[
          y^\tr=e_j^\tr A^{-1}=(a^\tr,b^\tr).
\]
The last $r$ columns give $a^\tr E=0$. Since $A_*E=EQ$ and $FE=I$, the first columns give $b=e_{v_0}$, hence $\one^\tr y=1$. Put $\gamma_i=a^\tr h_i$ and $\gamma_s=0$. If the $i$th departure is from $v_i'$, multiply $y^\tr A=e_j^\tr$ by $h_i$ extended by zeros to obtain
\[
        \gamma_i=(r/2)\gamma_{i+1}+h_i(j)-\one_{\{v_i'=v_0\}} .
\]
Here $Fh_i=e_{v_i'}$ by the normalization of $\mathcal{U}$. Every additive term is nonpositive and the last is $-2$, so $|\gamma_0|\ge 2(r/2)^{s-1}$. Some entry of $y$ thus has magnitude at least $2(r/2)^{s-1}/r$.

Append $e_j^\tr$ to $A$. The relation $(y,-1)$ is affine and unique up to scale, by invertibility of $A$. Delete all rows with zero coefficient. The remaining relation is primitive with a unit entry at the added row. The words are distinct, since a repeated pair would generate a relation of mass one. The positive mass is at least the magnitude of every entry. Since $n-s=2r$, taking logarithms gives the lower bound in~\eqref{eq:rawsize}. The upper bound follows by the same augmented determinant argument as in~\secref{sec:expose}, applied to this relation without any classification of the other words.

\subsection{Checking several blocks with one equation}\label{sec:recognition}

Call $(g,v)$ \emph{regular} when $v\ne g$ and $(g,v)\ne(g_0,v_0)$. For fixed $g$, write $p_g(v)$ for the destination immediately after $v\to g$ in the cyclic tour. It permutes the groups other than $g$. For a row in group $g$ at position $t$, the regular block $v$ is the word
\begin{equation}\label{eq:rowblock}
         x_{v,y}=\tfrac12(1-\mathcal{U}_{t,\pi_g(p_g(v))}\mathcal{U}_{y,\pi_v(g)}),
                        \qquad 0\le y<r .
\end{equation}
Here $x_v$ comprises the $r$ bits of group $v$ in the first $r^2$ positions. The diagonal block is the unit word at $t$. In each regular block the inner product of $x_v$ with $\mathcal{U}_{\cdot,\pi_v(g)}$ is extremal, either $r/2$ or $-r/2$. Either extreme uniquely determines the block among all Boolean words.

Amano~\cite[Theorem~2]{amano} uses sums of group indices to give a sign realization for a grid of rank-one sign blocks. We also group by sums, but need small integer coefficients in the equations and a short description of their right sides. We refine the sums by a squared distance. The parallelogram argument is related to the geometric construction of induced matchings by Alon, Moitra and Sudakov~\cite[Section~2.1]{ams}. We cover the full grid and order the matchings so that the tests recover each block with coefficients $0,\pm1$.

\begin{lemma}[Ordered tests]\label{lem:ordered}
The regular pairs admit a partition into $P\le r\exp(O(\sqrt{\log r}))$ matchings between row groups and column groups. For every fixed row group $g$, knowing the diagonal block, the omitted block if present, and the values
\begin{equation}\label{eq:tests}
        W_{\mathcal{M}}(x)=\sum_{(u,v)\in \mathcal{M}}\sum_{y=0}^{r-1}\mathcal{U}_{y,\pi_v(u)}x_{v,y}
                \qquad(\mathcal{M}\text{ a matching})
\end{equation}
of a specified row in that group forces all its regular blocks among Boolean words.
\end{lemma}
\begin{proof}
Represent the indices by distinct digit vectors in $\{0,\ldots,b-1\}^d$, with
$d=\lceil\sqrt{\log_2 r}\rceil$ and $b=\lceil r^{1/d}\rceil$. Identify each index with its vector for the following operations. Give a pair $(u,v)$ the color
\[
                      (u+v,\ \|u-v\|_2^2),
\]
using coordinatewise sums without carries. Each color is a matching by the first component, and there are at most $(2b-1)^d(1+d(b-1)^2)$ colors, since $b^d\le 2^d r$ and $\log b,d=O(\sqrt{\log r})$.

Fix $g$. Process its regular pairs $(g,v)$ by increasing squared distance. For another pair $(u,w)$ of that color, $g+v=u+w$ and $\|g-v\|=\|u-w\|$. The parallelogram identity gives
\[
              \|g-w\|^2+\|w-v\|^2=\|g-v\|^2 .
\]
Thus $w$ is strictly closer to $g$ than $v$ is. Its block in the target row is already known, including when it is a diagonal or omitted block. Subtracting all these contributions from~\eqref{eq:tests} leaves the extreme inner product for $v$, forcing its entire word. This proves the assertion by induction.
\end{proof}

\head{A graph interpretation}
This partition also gives a $2$-ranking of the rook graph in the sense of Almeter et al.~\cite[Section~3]{almeter}. Apply the coloring to the full grid, assigning distinct integer ranks to colors with shorter distances receiving higher ranks. No rank repeats within a row or column. If two opposite corners of a rectangle have equal rank, the distance identity makes each other corner strictly higher. Conversely, any such ranking gives suitable matchings. Read them from highest rank to lowest to perform the same elimination. In the reverse order each matching is induced in the union of itself and its predecessors, as in ordered Ruzsa--Szemer\'edi graphs~\cite[Definition~2]{bg}, except that our matching sizes may vary.

\head{A four-group example}
Index the Walsh matrix of order four by two-bit integers in increasing order and let $\pi_v(g)=g-v\bmod 4$. For the tour
\[
                  0,3,2,3,1,3,0,2,1,2,0,1,0
\]
the omitted block is $(0,1)$. Take row $(g,t)=(0,1)$. The diagonal and omitted blocks are $x_0=0100$ and $x_1=0000$. Write $h^{(j)}=\mathcal{U}_{\cdot,j}$. In the two-digit coloring, the matching $\{(0,2),(2,0)\}$ gives
\[
       h^{(2)}\cdot x_2+h^{(2)}\cdot x_0=3.
\]
Since $h^{(2)}\cdot x_0=1$, the other inner product must equal $2$, forcing $x_2=1100$. The matching $\{(0,3),(1,2),(2,1),(3,0)\}$ now gives
\[
 h^{(1)}\cdot x_3+h^{(3)}\cdot x_2+h^{(1)}\cdot x_1+h^{(3)}\cdot x_0=-3 .
\]
The last three terms sum to $-1$, forcing $x_3=0101$. All four blocks are now determined. The two test values were obtained from the target row. We next show how to specify these values economically for every row.

\subsection{Specifying the test values}\label{sec:readings}

Writing out a separate condition for every combination of row and test would be too expensive. For a primary row $(g,t)$ of $A$ the value of~\eqref{eq:tests} is
\begin{equation}\label{eq:routing}
   -\frac r2\sum_{v:(g,v)\in \mathcal{M}} \mathcal{U}_{t,\pi_g(p_g(v))}
         +\sum_{u:(u,g)\in \mathcal{M}} \mathcal{U}_{t,\pi_g(u)} .
\end{equation}
The first sum comes from a matching term that uses row group $g$. A term using column group $g$ instead reads the unit word on the diagonal. All remaining terms vanish by orthogonality in~\eqref{eq:rowblock} or because they read the zero block. Each sum has at most one term. For fixed $g$ and varying $\mathcal{M}$, each of the two lists of sums selects distinct entries of the same sign row $\mathcal{U}_{t,\cdot}$, with zeros in unused positions. For the first list this uses the bijectivity of $p_g$. This is the second use of the matching partition.

\head{Routing a row}
The standard Bene\v{s} network~\cite{benes} on $w_{\rm net}$ wires, $w_{\rm net}$ a power of two, can implement every permutation using $O(w_{\rm net}\log w_{\rm net})$ switches. Each switch passes its two inputs straight through or interchanges them. To see this, pair the inputs and pair the outputs. Connect their pairs by the requested permutation, giving a bipartite multigraph of degree two. Color its even cycles alternately red and blue, including cycles of length two. A first layer sends one color to each of two networks of half the size. A last layer sends their outputs to the correct positions. Recursion ends with one switch on two wires. A single wire needs none.

Use two networks with $w_{\rm net}$ the next power of two at least $P+r$. Supply the $r$ entries of $\mathcal{U}_{t,\cdot}$ and zeros. For each list and each $g$ the requested partial placement into the first $P$ outputs extends to a permutation. Fix the switch settings for every $g$ in advance. A one-hot vector for $g$ makes the control of each switch a sum of a subset of its bits. Transmit a sign by two bits indicating $+1$ and $-1$, with both zero for a blank. Each input bit is a linear form in the one-hot vector for $t$. Keep fresh output bits at every switch. Each switch uses only a constant number of bit products and linear equations. For example, with control $c$ and bits $v,w$ its outputs are $v-cv+cw$ and $w-cw+cv$. Products have unique Boolean realizations by~\eqref{eq:product}.

\head{Addresses and checks}
We specify the addresses also for the additional rows and account for any deletions. Use a first address $\alpha$ with $r+1$ positions, one per group and one extra. The second address $\beta$ has $r+2$ positions. Both sums are $a$. The primary positions $(g,t)$ use the first $r$ entries of each address. In the extra first position store the $r$ final rows of $A$, then $e_j^\tr$ and an unused zero word. Mark every other cell and each deleted row invalid. To read any bit table $(d_{uv})$ on this rectangle, form
\begin{equation}\label{eq:address}
                     \sum_u\alpha_u\Big(\sum_v d_{uv}\beta_v\Big).
\end{equation}
Each inner form is a bit. Realize each product, including zero positions, with the same slots. Require the validity reading to be $a$. Use the same operation to supply the sign, the unit index and the $b_0$ subset readings, with a dedicated bit for each output. No stored bit affects the number of slots.

Impose $\sum_i x_i\le na$. For a primary address use the following checks.
\begin{enumerate}[label=\textup{(\alph*)}]
\item Set the last $r$ entries of $x$ equal to the primary part of $\alpha$. This also holds on the extra rows.
\item Conditional on $\alpha_g=1$, require $\sum_y x_{g,y}=1$ and $\sum_y yx_{g,y}=\sum_{t<r}t\beta_t$. For $g=g_0$ also require $\sum_y x_{v_0,y}=0$.
\item Equate the tests~\eqref{eq:tests} to~\eqref{eq:routing}, using the network outputs.
\end{enumerate}
Every extra word has weight at most one. Its total and index-weighted sum determine it. Require these two values conditional on the extra first position, with right sides linear in $\beta$. To use (c) in both modes, form the bits $\delta_t=\alpha_r\beta_t$ for all second positions. Feed the network inputs from $\beta_t-\delta_t$ for $t<r$, so both networks transmit only blanks on an extra address. Add $\sum_t\delta_t W_{\mathcal{M}}(v_{r,t})$ to the right side of (c), where $v_{r,t}$ is the stored extra word at address $(r,t)$.

For an equality with linear difference $f$ required when a bit $e$ is set, use $-C_{\rm sw}(a-e)\le f\le C_{\rm sw}(a-e)$, choosing a polynomial bound $C_{\rm sw}$ for $|f|$ over all bit assignments with $a=1$. For example, take $C_{\rm sw}=2n^2$ for (b) and the extra mode. Even on an arbitrary input the index sum is at most $n(n-1)/2$ and its target at most $(r+2)n$. Give each slack $\lceil\log_2(2C_{\rm sw}+1)\rceil$ bits, and the slack in $\sum_i x_i\le na$ only $\lceil\log_2(n+1)\rceil$ bits. All forms are homogeneous, with any constant multiplied by $a$. Bound every auxiliary bit by $a$.

\head{All solutions of~\eqref{eq:lookup}}
If $a=0$, the bounds on $\xi$ and $\sum_i x_i\le na$ force every bit to vanish. Conversely the zero assignment satisfies the homogeneous equations. If $a=1$, the address sums and the validity test select a single retained row. Each inner sum in~\eqref{eq:address} is now a bit. Equation~\eqref{eq:product} determines every product and its three auxiliary bits uniquely. Thus the address fixes the table readings, the switch controls and, successively, both outputs at every switch.

At a primary address, (a) fixes the last $r$ bits and (b) fixes the diagonal unit word and the omitted zero block when present. Part (c) and Lemma~\ref{lem:ordered} then determine every regular block. At an extra address, the prescribed weight is at most one, so the weight and the index sum determine the word. Conversely, each retained word at its own address passes all these tests by construction. Each conditional equality has two slack values $C_{\rm sw}(a-e)\pm f$ in $[0,2C_{\rm sw}]$, even when the condition is inactive. Their binary expansions and that of $na-\sum_i x_i$ are unique. This proves both existence and uniqueness of the extension for each retained address.

\head{Uniform bounds}
Fix a constant $c_0$ with $b_0\le c_0\log n$. The networks use $O((P+r)\log(P+r))$ switches. The remaining tests and conditions need $O((P+r)\log n)$ auxiliary bits and equations including slacks, and the tables need $O(r(1+b_0))$. Reserve all product positions, including those whose inner sum is identically zero. The subsets change only the coefficients of the table readings. With $C_{\rm sw}=2n^2$ the largest slack digit has weight at most $2C_{\rm sw}=4n^2$. The indices, the two routing factors and the other coefficients, after collecting like terms, obey the same bound for large $n$. Thus both counts, the output positions and the coefficient bound can be fixed before any subset is specified. This proves Proposition~\ref{prop:table}.\hfill$\square$

\section{A uniform lift to a closed circuit}\label{sec:encoding}

The words of Proposition~\ref{prop:table} have the right relation but may have other Boolean points in their affine hull. The system~\eqref{eq:lookup} excludes these points. Appending the auxiliary bits directly would destroy the relation, since the sign bit alone has signed sum $S$. We show how to retain both properties at a fixed cost in length.

\begin{proposition}[Uniform lifting]\label{prop:lift}
Suppose $v_i\in\B^n$ have just the relation~\eqref{eq:original} up to scale, with primitive coefficients $\lambda_i\ne0$ and positive mass $S$. Suppose that for each choice of data bits on the rows, including $G_i=\one_{\{\lambda_i>0\}}$, a system of the form~\eqref{eq:lookup} has exactly the Boolean solutions
\[
                   (0,0,0),\qquad (v_i,1,\xi_i)\quad(1\le i\le m),
\]
with the data among the $\xi$ coordinates. Fix in advance upper bounds $k$ on both the number of auxiliary bits and the number of equations, and $\kappa$ on the absolute values of the integer coefficients. Take $k,\kappa$ polynomially bounded in $n$.

There is an even integer $L_0$ with $S\le L_0\le S n^{O(1)}$, fixed before the data are chosen, such that for every choice there is a closed circuit of length $L_0$ in
\begin{equation}\label{eq:dim}
                         n+O(k\log(2+\kappa))
\end{equation}
coordinates. Its primitive relation restricts to $\lambda$ on $m$ ordinary rows. For every data column $f$ the sum $\sum_i\lambda_i f_i$ is the product sum of two affine bits. Two additional affine bits agree precisely on the positive vertices of the circuit.
\end{proposition}

In particular, the data in Proposition~\ref{prop:table} give the products $S,\lambda_o,\sum_{i\in I_j}\lambda_i$. The overhead in~\eqref{eq:dim} is $\sqrt n\exp(O(\sqrt{\log n}))$. The order of the quantifiers matters. In \secref{sec:targets} the sets $I_j$ will encode a remainder computed using $L_0$.

\Needspace{17\baselineskip}
\head{Order of construction}
The parameters in the first three rows are fixed before any data are supplied.
\begin{center}
\renewcommand{\arraystretch}{1.08}
\begin{tabular}{@{}p{.26\linewidth}p{.67\linewidth}@{}}
\toprule
Stage & Objects determined at this stage\\
\midrule
Fixed input & $m$ words in $n$ bits, relation $\lambda$, positive mass $S$, bounds $k$ for the system size and $\kappa$ for its coefficients.\\
Uniform sizes & Bit width $h=\lceil\log_2(2+\kappa)\rceil$, list size $\ell=k(2h-1)$ and copy count $J=\max(2,\ell)$.\\
Fixed length & $L_0=S[2(J+2+2\ell)2^h-2]$.\\
\midrule
After the data & System $\mathsf{K}_x,\mathsf{k}_a,\mathsf{K}_{\xi}$, $k$ readings per row after padding, signed totals $z^*$, and ternary matrices $R,T$ of dimensions $O(kh)$.\\
Final realization & Positive vector $w$, Boolean rows and product readings.\\
\bottomrule
\end{tabular}
\end{center}
The proof first works in a linear space of signed totals. The Boolean realization is given separately in \secref{sec:lift}.

\subsection{The equations on signed totals}

Pad the list to $k$ bits by zeros, using equations forcing the new bits to vanish. The padded system has $k$ auxiliary bits and at most $2k$ equations. Collect like terms in each row before expanding its coefficients in binary. Permute the auxiliary positions, if necessary, so the sign bit always occupies the same position $G$. The signed totals belong to a linear space,
\begin{equation}\label{eq:Z}
          z^*=\sum_i\lambda_i\xi_i\in\cZ=\ker \mathsf{K}_{\xi},\qquad z^*_G=S .
\end{equation}
Indeed, sum the equalities in~\eqref{eq:lookup} with coefficients $\lambda_i$. We shall realize $z^*$ by a positive vector $w$. The two requirements on the realization serve different purposes. We need $\mathsf{K}_{\xi}Tu=0$ for any allowed vector $u$ so that changing a reading by $Tu$ preserves the lookup equations. We also need $Tu$ to determine $u$ so no new relation remains after the ordinary coefficients are fixed.

\begin{lemma}[Positive auxiliary coefficients]\label{lem:shift}
There are ternary matrices $R,T$, with entries in $\{-1,0,1\}$, such that
\begin{equation}\label{eq:iso}
                T:\ker R\longrightarrow\cZ\quad\text{is an isomorphism}.
\end{equation}
For a distinguished coordinate $\theta$, $u_\theta=(Tu)_G$ on $\ker R$. The solution $Rw=0$, $Tw=z^*$ is positive integral. Its sum depends only on $S,k,\kappa$ and is at most $S n^{O(1)}$. The dimensions of $R,T$ are $O(k\log(2+\kappa))$. In particular, the width $h$, list size $\ell$ and copy count $J$ in the table are used uniformly, even for terms that vanish for the chosen data.
\end{lemma}
\begin{proof}
The following choices are made before the data. Put
\[
  h=\lceil\log_2(2+\kappa)\rceil,\qquad
  \ell=k(2h-1),\qquad J=\max(2,\ell).
\]
For each variable $z_i$ reserve $z_i,2z_i,\ldots,2^{h-1}z_i$, and one copy for each of the $h-1$ doublings. Thus there are exactly $\ell$ variables $y_j$, the original $z_i$ first. To double a variable make a copy by one equation and add it to the original by a second. Use the same lists in all equations of $\mathsf{K}_{\xi}z=0$, reading coefficients by signed binary expansions. Keep unused positions. This ternary system determines all $y$ uniquely from $z\in\cZ$.

Make a separate coordinate $\theta$, with a chain of $h$ doublings to form $\Lambda=2^h\theta$ and $J$ copies $\Lambda_1=\Lambda,\Lambda_2,\ldots,\Lambda_J$, counting the end of the chain once. Replace each $y_j$ by two variables $p_j,n_j$ and impose
\begin{equation}\label{eq:shift}
          p_j+n_j=\Lambda_1+\Lambda_2,\qquad
          y_j=p_j-\Lambda_1,\qquad \theta=p_G-\Lambda_1 .
\end{equation}
The middle equality denotes substitution, with the original position for $z_G$ indexed by $G$. In each old equation use a different copy of $\Lambda$ for each substitution, with the same copies available again in the next equation. The final equality is imposed just once. All coefficients are ternary. Let $R$ be this system and let $T$ read $p_i-\Lambda_1$ at the original positions. If the padded matrix $\mathsf{K}_{\xi}$ has $t$ rows, $R$ has $d=2\ell+2h+J$ columns and $d-k+t$ rows. Indeed there are $\ell-k$ equations for the old doublings, $t$ for $\mathsf{K}_{\xi}$, $2h+J-1$ for the chain and its copies, $\ell$ for the pair sums and one for $\theta$.

Given $z\in\cZ$, recover $y$, set $\theta=z_G$ and then determine the chain, the copies and the pairs. Conversely substitution recovers the original system, proving~\eqref{eq:iso}. These steps require no division, so the same isomorphism holds over every field, including in characteristic two. For $z^*$ all $|z^*_i|\le S$, hence $|y_j|\le2^{h-1}S<\Lambda$. Each pair is $(\Lambda+y_j,\Lambda-y_j)$, with sum $2\Lambda$. The chain, including its starting coordinate, its intermediate copies and its $J-1$ extra final copies, has sum
\[
       S+3(2^h-1)S+(J-1)2^h S.
\]
Adding $2\ell\,2^h S$ gives $\sum_j w_j$, independent even of the entries of $\mathsf{K}_{\xi}$ once $k,\kappa$ have been fixed. This also proves positivity, integrality and the size bounds.
\end{proof}

\subsection{Realizing the equations by Boolean columns}\label{sec:lift}

Pairing coefficients with their negatives is the basic operation in a Lawrence lifting~\cite[Section~1]{ss}. We use the tags, crossed pairs and equation columns of He~\cite[Proposition 1]{he}, as well as his argument with an inactive copy. His proposition assumes a one-dimensional kernel. The same argument forces the inactive coefficients into $\ker R$ in any dimension. Here we also have to recover an ordinary row. The observation columns do so by correcting its readings through~\eqref{eq:iso}.

Take the $m$ ordinary rows with coordinates $(x,a)=(v_i,1)$. For every column $j$ of $R$ add the four rows
\[
                    \mathsf{P}_{j1},\ \mathsf{M}_{j1},\ \mathsf{P}_{j2},\ \mathsf{M}_{j2},
\]
all with $(x,a)=0$. The second index is called the copy. Add one further pair $\mathsf{P}_{\theta3},\mathsf{M}_{\theta3}$ for the distinguished variable, again with zero base coordinates. For a ternary row $r$ with one entry per column of $R$ and $c=1,2$, put
\[
           E_c(r)=\{\mathsf{P}_{jc}:r_j=1\}\cup\{\mathsf{M}_{jc}:r_j=-1\}.
\]
A set in the following table denotes the support of a column on the auxiliary rows. Columns for a given copy are zero on other copies unless explicitly specified.
\begin{center}
\renewcommand{\arraystretch}{1.17}
\begin{tabular}{@{}lll@{}}
\toprule
Column & Entry on ordinary row $i$ & Auxiliary support\\
\midrule
Tag of a pair & $0$ & $\{\mathsf{P}_{jc},\mathsf{M}_{jc}\}$\\
Cross between two copies & $0$ & $\{\mathsf{P}_{jc},\mathsf{M}_{jc'}\}$, $c\ne c'$\\
Equation $r$ of $R$ & $0$ & $E_c(r)$ and $E_c(-r)$, separately\\
Observation $s$, first & $\xi_{i,s}$ & $E_c(-T_s)$\\
Observation $s$, second & $1-\xi_{i,s}$ & $E_c(T_s)$\\
Sign column & $G_i$ & $\{\mathsf{M}_{\theta3}\}$\\
\bottomrule
\end{tabular}
\end{center}
Take every tag and both ordered crosses between every two copies of the same variable, including the third copy of $\theta$. The equations and observations are used in copies 1 and 2 only. Here $T_s$ denotes row $s$ of $T$. The observation columns record $\xi_i$ on the ordinary rows. The base word and the observed sign bit distinguish ordinary rows. Indeed, identical base words would give a relation on just two rows, so by uniqueness and full support those would be the only two rows, of opposite signs. Tags distinguish pairs and a cross distinguishes the members of each pair. Figure~\ref{fig:cross} shows how the two kinds of column work together.

\begin{figure}[htbp]
\centering
\setlength{\unitlength}{1pt}
\setlength{\fboxrule}{1.08pt}\linethickness{1.08pt}
\begin{picture}(394,117)
\small
\put(0,99){\makebox(83,15){Copy $c$}}
\put(111,99){\makebox(83,15){Copy $c'$}}
\put(5,71){\framebox(72,23){$\mathsf P_{jc}\quad x$}}
\put(5,12){\framebox(72,23){$\mathsf M_{jc}\quad y$}}
\put(116,71){\framebox(72,23){$\mathsf P_{jc'}\quad 0$}}
\put(116,12){\framebox(72,23){$\mathsf M_{jc'}\quad 0$}}
\put(41,35){\line(0,1){36}}
\put(152,35){\line(0,1){36}}
\put(44,47){\makebox(24,13)[l]{tag}}
\put(155,47){\makebox(24,13)[l]{tag}}
{\color{link}\linethickness{1.2pt}
\put(67,71){\line(5,-3){60}}
\put(67,35){\line(5,3){60}}}
\put(207,95){\makebox(0,0)[l]{\textbf{Column values}}}
\put(207,71){\makebox(0,0)[l]{Left tag}}
\put(286,71){\makebox(0,0)[l]{$x+y$}}
\put(207,52){\makebox(0,0)[l]{Right tag}}
\put(286,52){\makebox(0,0)[l]{$0$}}
\put(207,33){\makebox(0,0)[l]{First cross}}
\put(286,33){\makebox(0,0)[l]{$x+0=x$}}
\put(207,14){\makebox(0,0)[l]{Reverse cross}}
\put(286,14){\makebox(0,0)[l]{$y+0=y$}}
\end{picture}
\caption{Closure in Proposition~\ref{prop:lift}. Each segment joins
the two rows selected by one column. After subtracting a multiple of
the full relation, the inactive primary copy $c'$ has both coefficients
zero. Each diagonal now reads one coefficient in copy $c$. Both $x$
and $y$ must therefore be bits. For $j=\theta$ this also works with
$c=3$.}
\label{fig:cross}
\end{figure}

\head{The relation}
The proposed coefficients are $\lambda_i$ on ordinary rows and $(w_j,-w_j)$ on every pair for $j$, including $w_\theta=S$ on the third pair. They balance the tags and crosses. They balance the equation columns since $Rw=0$, the observations since $Tw=z^*$, and the sign column since $w_\theta=S$.

Conversely let $b_i$ be the ordinary coefficients of a relation. The marker and the base columns give $\sum_i b_i=0$ and $\sum_i b_i v_i=0$. The tags force opposite coefficients on each pair. The crosses make them the same in each copy, say $(u_j,-u_j)$. The equations force $Ru=0$, and the first observations give
\[
                         \sum_i b_i\xi_i=Tu\in\cZ .
\]
The marker and the base columns already force $b$ to be a multiple of $\lambda$ by~\eqref{eq:original}. By~\eqref{eq:iso}, $u$ is the same multiple of $w$. This proves uniqueness. The displayed relation is primitive because $\lambda$ is primitive, and every entry is nonzero.

\head{The entire Boolean intersection}
Consider any real affine combination of the constructed rows whose result is Boolean. Denote its ordinary coefficients again by $b_i$. The marker $a$ plus all the tags is identically one. Exactly one of these bits is set. Call a primary copy inactive if all its tags vanish. At least one primary copy is inactive.

In such a copy the coefficients of each pair are opposite, say $(u_j,-u_j)$. For each equation the two corresponding columns sum to zero, because their sum is a sum of inactive tags. Both are Boolean, so both vanish and $Ru=0$. The first observations in this copy give
\begin{equation}\label{eq:effective}
             \widehat\xi=\sum_i b_i\xi_i-Tu,\qquad
             0\le\widehat\xi\le a\one .
\end{equation}
Indeed the two observations of each bit sum to $a$ in the inactive copy. Since $\mathsf{K}_{\xi}(Tu)=0$, taking the same linear combination of~\eqref{eq:lookup} on the ordinary rows gives $\mathsf{K}_x x+\mathsf{k}_a a+\mathsf{K}_{\xi}\widehat\xi=0$. Thus $(x,a,\widehat\xi)$ is one of the stipulated Boolean solutions of~\eqref{eq:lookup}.

Let $p=0$ if the solution is zero, and let $p$ be the $i$th unit vector if the solution is $(v_i,1,\xi_i)$. The marker and base coordinates give $\sum_i(b_i-p_i)=0$ and $\sum_i(b_i-p_i)v_i=0$. Thus $b-p=\beta\lambda$ by~\eqref{eq:original}. In the inactive primary copy,
\[
                 Tu=\sum_i(b_i-p_i)\xi_i=\beta z^*=T(\beta w).
\]
Both $u$ and $w$ belong to $\ker R$, so injectivity in~\eqref{eq:iso} gives $u=\beta w$.

Subtract $\beta$ times the full relation. The represented point is unchanged, the ordinary coefficients are now $p$, and all coefficients in the inactive copy vanish. As in Figure~\ref{fig:cross}, the two ordered crosses between any other pair and its counterpart in the inactive copy now read the two individual coefficients of that pair, including those of the third pair for $\theta$. These coefficients are therefore bits. If $a=1$, the ordinary unit vector accounts for the whole affine sum. If $a=0$, the unique nonzero tag selects the only pair with a nonzero coefficient. In either case the point is a listed row. This proves closure.

\head{Length, products and signs}
The positive mass of the resulting circuit is
\[
       L_0=2S+2\sum_j w_j
           =S\bigl(2(J+2+2\ell)2^h-2\bigr).
\]
Here the second $S$ comes from the third pair. Lemma~\ref{lem:shift} gives an even length fixed before the data, within the stated bound. If $R$ has $d$ columns and $e$ rows, we use $m+4d+2$ points and $n+7+4(d+e+k)$ coordinates. Indeed there are $2d+1$ tags, $2d+4$ crosses, $4e$ equation columns, $4k$ observations, a marker and a sign column in addition to the base. Since $e=d-k+t$ and $t\le2k$, the dimension is at most $n+7+8(d+k)$, proving~\eqref{eq:dim}.

Multiplying $a$ by a first observation selects exactly the ordinary rows with that data bit set. This gives all the asserted product sums. Finally take the following two affine bits.
\begin{enumerate}[label=\textup{(\arabic*)}]
\item The marker plus the sum of all tags in copy 1.
\item The sign column plus the sum of the crosses supported on $\{\mathsf{P}_{j1},\mathsf{M}_{j2}\}$.
\end{enumerate}
Each sum has disjoint supports. On ordinary rows the bits agree precisely when $G_i=1$. On every pair they agree at $\mathsf{P}$ and differ at $\mathsf{M}$, including the third pair. All $w_j$ are positive. This proves Proposition~\ref{prop:lift}.\hfill$\square$

\begin{example}[Two independent auxiliary directions]\label{ex:kernel}
This example illustrates the last step, with $R,T$ supplied directly. The ordinary words $00,10,01,11$ have coefficients $(1,-1,-1,1)$. On a word $(x,y)$ use $z=xy$ and $t=(1-x)(1-y)$ and take the readings
\[
        (z+t,z,x-z,y-z,x+y-z,t,1-x-t,1-y-t,2-x-y-t).
\]
Homogenize the constants with $a$ and bound the readings by $a$. The readings in the two product blocks force the stated values by~\eqref{eq:product}. The first bit is the sign bit. In the homogeneous equations on signed totals take variables $(Z,U,\theta)$ with $\theta=Z+U$. Here $R=(1,1,-1)$ and
\[
            T(Z,U,\theta)=(\theta,Z,-Z,-Z,-Z,U,-U,-U,-U).
\]
The zero mode follows already from $x-z,y-z$ and the bounds on the readings. Both directions survive in $\ker R$. The ordinary coefficients determine the two totals $Z=U=1$ at the primitive scale, so $w=(1,1,2)$ and $L_0=12$. The array has $4+4\cdot3+2=18$ rows and $61$ columns. This example uses neither the routing construction nor the uniform shift.

For instance, suppose the tag for $Z$ in copy 1 is set in a Boolean affine combination. Copy 2 is inactive. It gives zero base word, so the ordinary coefficients are $\beta(1,-1,-1,1)$. Its observations for $z,t$ force $u_Z=u_U=\beta$, hence $u_\theta=2\beta$. Subtract $\beta$ times the full relation. Copy 2 now has zero coefficients. Its two crosses with the tagged pair read the two remaining coefficients on that pair. They are bits summing to one. All other pairs have zero tag, and their crosses to copy 2 force both coefficients to vanish.
\end{example}

\section{Prescribing the first length}\label{sec:targets}

The next two lemmas control the cost of changing the length. The first gives small circuits for binary digits. The second represents an arbitrary remainder by small nonnegative coefficients, up to a fixed offset.

\subsection{Two small boards and a rounding argument}

Use the row and column construction of Taylor and Zwicker~\cite{magic}. In the $r^2$ cells of a square, take the $r$ row indicators and the $r$ column indicators, for $r\ge2$. A relation satisfies $\alpha_i+\beta_j=0$ at each cell, so its primitive form consists of the rows against the columns, with every multiplicity one.

An affine combination has entries $a_i+b_j$ with total sum $r$. If the array is Boolean and both lists are nonconstant, each list has range at least one, since its differences are differences between entries. The range of the array would be at least two. Thus it is constant along rows or along columns. Its total sum forces one row or one column. This proves closure. The equation fixing total weight involves every coordinate, so Lemma~\ref{lem:expose} applies even for $r=2$. A product of two distinct cells on a line selects its indicator alone, giving product sum $1$ or $-1$.

\begin{lemma}\label{lem:even}
For every integer $s\ge1$ there is a closed circuit of length $2s$ in $O(1+\log s)$ coordinates with product sums $1$ and $s$. Two affine bits can be chosen to agree exactly at its positive coefficients.
\end{lemma}
\begin{proof}
Start with the square of order two, with rows positive. Its first two cells in the top row agree exactly on the positive vertices. In a join, the two bits specifying agreement can be combined piecewise. When the sign on one part reverses, complement one of its two bits first.

Suppose the current length is $2t$. Join another square of order two, using a negative unit product on the square. With the old product sum $t$, the new length is $4t$. A positive unit on the new square now contributes $t$. Combining the two factors piecewise with those for the old $t$ gives product sum $2t$. Alternatively join at the old unit product. This increases the length by two, and combining the old $t$ with a positive unit on the square gives $t+1$. In both operations the original unit remains available by zero extension.

These operations replace $t$ by $2t$ or $t+1$. Read the binary digits of $s$ after its leading one, doubling for every digit and adding one for each digit equal to one. Each operation costs nine coordinates by Lemma~\ref{lem:join}.
\end{proof}

\begin{lemma}[Rounding]\label{lem:round}
Use the binary table in Proposition~\ref{prop:table} and put $B=n+2$. For each integer $0\le r<S$ there are integers $0\le d_i\le2B$ satisfying
\begin{equation}\label{eq:round}
                       \sum_i|\lambda_i|d_i=2BS+r.
\end{equation}
\end{lemma}
\begin{proof}
Use the rounding argument of Prajapati~\cite[Lemma~5.1]{praj}. Write $u_i=|\lambda_i|$. Since $u_o=1$, both the integer vector $d'=r e_o$ and the real vector $b=(r/(2S))\one$ have dot product $r$ with $u$. The columns of the matrix with rows $\operatorname{sgn}(\lambda_i)(1,v_i)$ span $u^\perp$ by~\eqref{eq:original}. Expand $d'-b$ in a basis of these columns. Round the coefficients to nearest integers and subtract the resulting integral combination from $d'$. The new integer vector $d''$ still has dot product $r$ with $u$. Each entry of a basis column has absolute value at most one, hence
\[
           \|d''-b\|_\infty\le (m-1)/2\le(n+1)/2 .
\]
Take $d=d''+B\one$. This works because $0\le b_i<1/2$.
\end{proof}

\subsection{The order of choices}

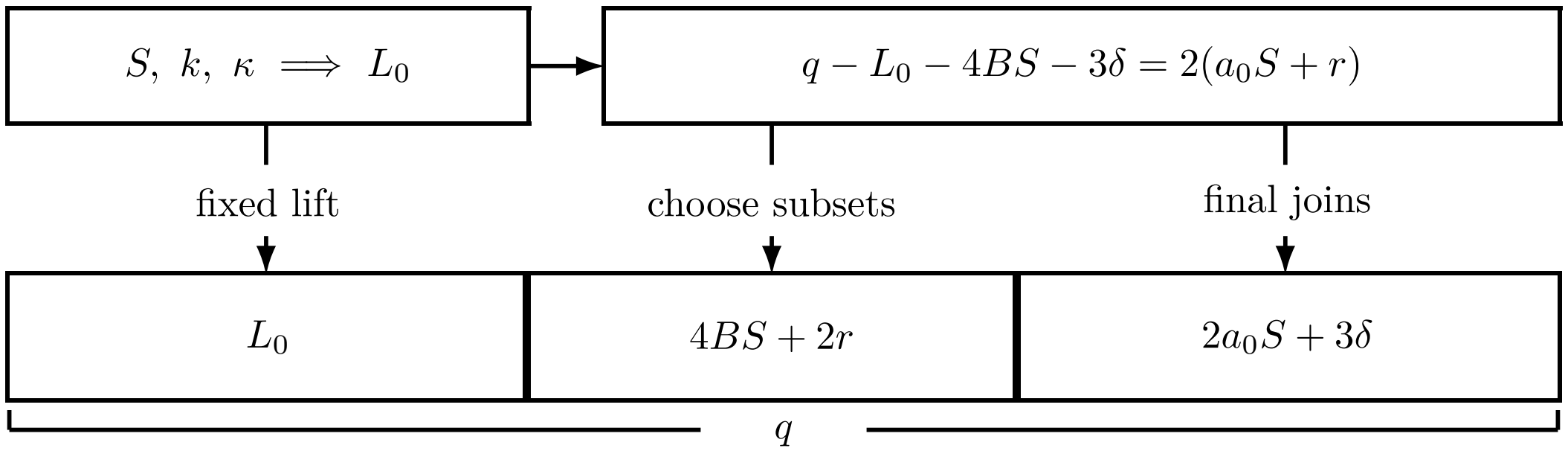
\begin{figure}[htbp]
\centering
\setlength{\unitlength}{1pt}
\setlength{\fboxrule}{1.08pt}\linethickness{1.08pt}
\begin{picture}(394,126)
\small
\put(1,92){\framebox(131,28){$S,\ k,\ \kappa\ \Longrightarrow\ L_0$}}
\put(132,106){\vector(1,0){20}}
\put(152,92){\framebox(241,28){$q-L_0-4BS-3\delta=2(a_0 S+r)$}}
\put(66,92){\line(0,-1){11}}
\put(66,63){\vector(0,-1){10}}
\put(194,92){\line(0,-1){11}}
\put(194,63){\vector(0,-1){10}}
\put(324,92){\line(0,-1){11}}
\put(324,63){\vector(0,-1){10}}
\put(1,62){\makebox(131,19){fixed lift}}
\put(132,62){\makebox(124,19){choose subsets}}
\put(256,62){\makebox(137,19){final joins}}
\put(1,22){\framebox(131,31){$L_0$}}
\put(132,22){\framebox(124,31){$4BS+2r$}}
\put(256,22){\framebox(137,31){$2a_0 S+3\delta$}}
\put(1,14){\line(1,0){175}}
\put(1,14){\line(0,1){5}}
\put(218,14){\line(1,0){175}}
\put(393,14){\line(0,1){5}}
\put(177,5){\makebox(40,16){$q$}}
\end{picture}
\caption{Choosing the length in \eqref{eq:residual}. Reserve the
data positions before solving for $a_0,r$. The middle increment
equals $2\sum_i|\lambda_i|d_i$. Choosing the subsets that encode
$d_i$ leaves $L_0$ unchanged. The three lower entries add to $q$.
Widths are schematic.}
\label{fig:length}
\end{figure}

Figure~\ref{fig:length} separates the fixed quantities from the choices that depend on the remainder. Fix a large integer $q$ and let $X=X(q)$. Apply Proposition~\ref{prop:table} at $Y=X-\sqrt X$. Then
\[
              \sqrt X\le X-n\le\sqrt X\exp(O(\sqrt{\log X})).
\]
The upper bound on $\log S$ in~\eqref{eq:rawsize} costs only $O(\log n)$, whereas the lower bound costs $O(\sqrt n\log n)$. Applying the mean value theorem with $\Phi'(x)=\frac12\log x+\frac12-\log2$ gives
\begin{equation}\label{eq:room}
       \log(q/S)=\Theta((X-n)\log X)\le\sqrt X\exp(O(\sqrt{\log X})).
\end{equation}
In particular $q/S$ dominates every fixed power of $X$.

Reserve two data bits for each digit position from zero through $\lfloor\log_2(2B)\rfloor$. Fix all sizes in~\eqref{eq:lookup} and Proposition~\ref{prop:lift} and compute $L_0$ without choosing the subsets. Put $\delta=q\bmod 2$. Since $L_0/S$ is polynomially bounded and $L_0$ is even, for large $q$ there are integers $a_0\ge0$ and $0\le r<S$ determined by
\begin{equation}\label{eq:residual}
                   q-L_0-4BS-3\delta=2(a_0S+r).
\end{equation}

Use Lemma~\ref{lem:round} for this $r$. At each position $j$, starting at zero, choose the two subsets to be the indices with bit $j$ of $d_i$ set, separated by the sign of $\lambda_i$. Now construct the circuit of Proposition~\ref{prop:lift}. For each nonempty subset join a circuit of length $2^{j+1}$ from Lemma~\ref{lem:even}, oriented to have a negative unit product. Use the product sum of the designated subset on the first side. A reversal of the relation on the second side can always supply the requested sign. Since each subset has just one sign, that product sum is nonzero. The increase in length over all these joins is
\[
                 2\sum_i|\lambda_i|d_i=4BS+2r .
\]
If $a_0>0$, join the circuit of length $2a_0$ at product sum $S$. If $\delta=1$, join the square of order three at product sum $\lambda_o=\pm1$. All six vertices of that square therefore have absolute multiplicity one. The increments are $2a_0S$ and $3\delta$, respectively. Lemma~\ref{lem:join} keeps all earlier products available on their original rows. This is why the order of the joins does not alter the calculation. Equation~\eqref{eq:residual} gives length exactly $q$, with closure and primitivity at every step.

\subsection{Dimension, padding and restrictions}\label{sec:padding}

The digit joins cost $O((\log n)^2)$ coordinates. The last two joins cost $O(1+\log(q/S))$ in total. By~\eqref{eq:dim} and~\eqref{eq:room}, the dimension is at most
\begin{equation}\label{eq:dimension}
              X+\sqrt X\exp(C_0\sqrt{\log X})
\end{equation}
for an absolute $C_0$ and all large $q$. This estimate is for the unpadded construction. We account for the extra coordinates needed at a specified $N$ below.

Delete constant columns. Among columns equal up to complementation retain only one representative. This projection has an affine inverse on its image, restoring each deleted column by a constant, a copy or a complement. The inverse maps Boolean points to Boolean points. Hence closure, the relation, and the length are preserved. The remaining columns are nonconstant and pairwise distinct even after arbitrary coordinate complements. For $q>2$ the circuit has more than four vertices. Indeed, a Boolean circuit on four vertices has a two-against-two relation with equal absolute coefficients, as shown below. Lemma~\ref{lem:expose} now gives the required game. It is complete since there is no two-trade. Both fixing an input and identifying any two inputs omit at least one tied vertex, hence give threshold functions. This proves the stronger inverse upper bound including the identification requirement.

For the four-vertex assertion, a Boolean vertex is extreme, so a relation on four points must place two on each side. Every nonconstant column then selects one point on each side, since the two positive masses and the two negative masses are nonzero and have equal totals. The two possible matchings between the two sides must both occur, or two points would coincide. Thus all four masses are equal. No three distinct Boolean vertices are collinear.

To reach any larger dimension, duplicate a nonconstant column after orienting the circuit. This preserves closure and the relation by the same affine inverse argument. Split the positive weight among the copies and perturb within the space of valid equations as in Lemma~\ref{lem:expose} to exclude all unlisted ties. The assertion on fixing variables survives duplication. Identifying two copies preserves the trade, so we use a different extension for Theorem~\ref{thm:id}.
 By~\eqref{eq:det}, $\Phi(X(q))\le\Phi(\rho(q))+O(\log\rho(q))$. The mean value theorem gives $\rho(q)\ge X(q)-O(1)$. Inverting $\Phi$ to first order yields the asymptotic equivalent in Corollary~\ref{cor:main}.

Take $C>C_0$ in~\eqref{eq:range}. There $X\le N$, and $\Phi'(x)\le\log N$ on $[4,N]$. Consequently
\[
           N-X\ge \sqrt N\exp(C\sqrt{\log N})/\log N.
\]
For every fixed $A>0$ the following comparison holds uniformly for $4\le X\le N$.
\begin{equation}\label{eq:nslack}
      \frac{E_{C_0}(X)+A\log N}{E_C(N)/\log N}
        \le (\log N)e^{-(C-C_0)\sqrt{\log N}}
              +\frac{A(\log N)^2}{E_C(N)}=o(1).
\end{equation}
Hence~\eqref{eq:dimension} fits together with $O(\log N)$ extra coordinates. For the finitely many smaller $q\ge3$ use the square of order $q$ and duplicate columns as necessary.

For $q=2$ and $N\ge6$ split the voters into groups of sizes $3$ and $s=N-3$. In a group of size $r$ use weights
\[
                       1,2,4,\ldots,2^{r-2},\ 2^{r-1}-1
\]
with target $2^{r-1}-1$. Multiply the second group's weights and target by seven, and use the sum of the two group targets as the quota. The first group has total six, so equality requires equality in each group. Each group can select either its last voter alone or all the others. The four tied vertices form a parallelogram with one primitive relation of length two. Label the opposite corners alike and use opposite labels for the two diagonals. All weights are distinct and positive, so replacement by a heavier voter preserves every win. Every column varies on the four ties. The conclusion follows as in Lemma~\ref{lem:expose}.

Taking the largest integer in~\eqref{eq:range} and applying~\eqref{eq:det} proves~\eqref{eq:F}, increasing $C$ once to absorb the loss from rounding down. This finishes Theorem~\ref{thm:main} and Corollary~\ref{cor:main}. The identification assertion about the inverse applies already at the projected dimension before padding.\hfill$\square$

\subsection{Dimension under identification of voters}\label{sec:id}

We prove Theorem~\ref{thm:id}. Place a shortest trade in a $2q$-row array with repetitions, listing the wins first. Its allowed columns form the antecedent of the constraint $B_q$ in Couceiro et al.~\cite[Lemma~2.3]{cls}. If two columns agree, the same trade survives identification of these two inputs. Hence the columns are distinct. A column with $i$ ones in its first half must have $i$ ones in its second half. The number of choices is
\begin{equation}\label{eq:cap}
                 \sum_{i=0}^q\binom qi^2=\binom{2q}{q}.
\end{equation}
The two constant columns are excluded when fixing each input must give a threshold function.

\head{Adding distinct columns}
Suppose a circuit is already exposed by positive weights. Any list of affine bits can be appended as coordinates with their prescribed orientations. In this subsection we will choose them to keep all columns distinct. Indeed, write each new bit as $b_j(v)=a_j\cdot v+c_j$. Give all new coordinates a common small positive weight $\varepsilon$ and subtract $\varepsilon\sum_j a_j$ from the old weight vector. The old weights stay positive and the listed points remain tied, with the quota adjusted by $\varepsilon\sum_j c_j$. The affine hull of the enlarged list is the graph of the affine functions over the old hull, so closure and the relation are preserved. As in Lemma~\ref{lem:expose}, a generic small rational perturbation among equations of this hull excludes all other ties while preserving positivity. This argument also allows two complementary columns to be present simultaneously.

On the square of order $q$, the $q^2$ cell columns are distinct, nonconstant and balanced. Every column counted in~\eqref{eq:cap} is affine on the square because its only relation has opposite unit coefficients on the two sides. The constant-weight equation allows positive exposure without coordinate flips, by the same perturbation. Append any desired number of unused columns, omitting constants if required. Distinctness ensures that each identification omits some tied point. Nonconstancy gives the analogous conclusion for fixing an input. This proves the assertion starting at $q^2$.

\head{Relation to majority frames}
At $H(q)$, negate the losing rows in sign coordinates. The columns are then all sign vectors on $[2q]$ with $q$ plus signs, exactly the core table of Moss and Pedersen~\cite[Sections~4--7]{mp} for $k=q-1$, up to order. The games need not agree off this table. In their self-dual game, negating losses turns any trade into a zero sum of winners. By their Lemmas~5.1, 5.3 and~6.2 and the proof of Theorem~7.1, it uses all core rows equally often. Conversely any split into two groups of $q$ rows gives a trade by negating the second group. Distinct columns therefore preclude trades after identification. Index columns by their sets of plus signs. Fixing $A$ to one and $A^c$ to zero forces exactly the rows in $A$ to be wins. This split survives, and only $A,A^c$ are constant on the resulting trade. Thus their construction also gives both endpoints.

\head{Starting with fewer voters}
For $q\ge4$ use the construction of Gvozdeva and Slinko~\cite[Theorem~5 and Corollary~3]{gs} with $q+1$ ordinary voters and $q$ heavy voters. We spell out why its positive quota layer gives all the extensions needed here. By the Fishburn condition~\cite[Definition~7 and Lemma~1]{gs}, the nonnegative ordinary weights have precisely $q$ nonzero ternary relations up to sign. Orient them to sum to zero. Every proper subfamily is independent. In fact all weights are positive. If the weight at $j$ were zero, $e_j$ would be a relation. In a relation independent of $e_j$, change entry $j$ from zero to one or from a nonzero value to zero. The resulting relation, the original one and $e_j$ would be three distinct relations up to sign, yet linearly dependent, contradicting $q\ge4$.

Write relation $i$ as the difference of disjoint sets of common weight $s_i$. Choose a quota $Q$ larger than twice the total ordinary weight and give heavy voter $i$ weight $Q-s_i$. A tie must contain exactly one heavy voter, say $i$. Only the indicated two ordinary sets have weight $s_i$. Otherwise the three pairwise differences of three distinct equal-weight sets would be dependent and nonproportional, since three distinct Boolean points cannot be collinear. This contradicts independence of any three of the $q\ge4$ relations. Thus there are exactly $q$ pairs of ties, each with its private heavy voter.

In any real relation the heavy columns force opposite coefficients within each pair. The ordinary columns then force a common multiplier on the oriented differences. Thus the ties form an affine circuit with all absolute coefficients one. They are closed because the quota layer contains no other points. Remove constant and duplicate columns, combining weights and adjusting the quota. The inverse projection uses constants and copies, preserving the circuit and closure. The reduced circuit has at most $2q+1$ columns, all nonconstant and distinct. Every balanced column on its $2q$ rows is again affine. The extension argument proves part~\textup{(i)}.

\head{Fewer than $q^2$ voters}
For part~\textup{(ii)} we may still use the square whenever $q^2\le N$. In the remaining case $q>\sqrt N$. We build a short list of rows carrying many additional affine bits. Set $k=\lceil\log_2(N+1)\rceil$. In~\eqref{eq:residual}, $a_0>k$ for all sufficiently large $N$, uniformly in this case. Indeed $N<q^2$ implies $k=O(\log q)=O(X\log X)$, and by~\eqref{eq:room} the quotient $q/S$ dominates every fixed power of $X$, while $L_0/S$ and $B$ are polynomially bounded.

When constructing the circuit of length $2a_0$, start with length $2(a_0-k)$ and perform $k$ of the unit increments from Lemma~\ref{lem:even}. This costs $O(\log N)$ additional coordinates, absorbed by~\eqref{eq:nslack}. Each of the $k$ added squares has a disjoint set of vertices whose indicator is an affine bit. In fact its signed total is zero, and all later joins preserve this fact. Taking nonempty unions gives at least $2^k-1\ge N$ distinct nonconstant affine bits on the final circuit. The original rows are outside all these unions.

Delete redundant columns and expose as in \secref{sec:padding}. The affine bits just counted remain affine and distinct under projection and complementation. If the dimension is $d\le N$, at most $d$ of them are already columns. Append $N-d$ unused ones by the positive extension above. Every identification and every single fixing now omits some tied point. Completeness for $q>2$ follows from absence of two-trades. This finishes the proof of Theorem~\ref{thm:id}.\hfill$\square$

\section{A single quadratic term}\label{sec:gate}

When $c\ne0$ and the score in~\eqref{eq:gate} is increasing, normalizing it gives a $2$-additive capacity in the sense of Uyan{\i}k et al.~\cite[Section~2]{uy}. We allow arbitrary linear coefficients in the lower bound, restrict the quadratic part to one pair and measure its coefficient relative to the score gap.

Write $b=x_i,z=x_j$ in~\eqref{eq:gate}. For a trade of length $q$ let $\Delta$ be the sum on winners minus the sum on losers, counting repetitions. Since $2bz=b+z-|b-z|$, linear balance gives
\begin{equation}\label{eq:quad}
         q\eta\le c\Delta(bz),\qquad
         2\Delta(bz)=-\Delta |b-z|,\qquad
         |\Delta(bz)|\le\lfloor q/2\rfloor .
\end{equation}
These are the two lower bounds of Theorem~\ref{thm:gate}, since integer scores have gap at least one. For integral scores with $|c|=2$ every trade must have even length. When $q$ is odd, equality in the last inequality requires a coalition of multiplicity one. Indeed, after complementing $z$ for the count if necessary, assume $\Delta(bz)\ge0$. Then $q-2\Delta(bz)$ counts winning occurrences with $b\ne z$ and losing occurrences with $b=z$. All occurrences of one coalition contribute together.

\begin{lemma}[A fixed pair of variables]\label{lem:fixed}
Take the game of Lemma~\ref{lem:expose} with exposed circuit $V$ of length $q$. For a pair $b,z$ put $d=\Delta_V(b,z)$. If $d=0$ no representation with that pair exists. If $d\ne0$, the minimum of $|c|/\eta$ is $q/|d|$.

Suppose the matrix $A$ of rows $(1,v)$ has rank $|V|-1$ modulo every prime. For $c\in\Z$ and $e\in\pos$ there is an integral representation with coefficient $c$ and gap exactly $e$ if and only if
\begin{equation}\label{eq:lattice}
           cd-qe\in\left\{\sum_{v\in V}|\lambda_v|t_v:
                                 t_v\in\Z_{\ge0}\right\}.
\end{equation}
If a multiplicity is one this reduces to $cd\ge qe$, giving minimum integral magnitude $\lceil q/|d|\rceil$ for $d\ne0$. All realizations here can have positive linear coefficients.
\end{lemma}
\begin{proof}
For an integral representation subtract the minimum winning score. On the ties the resulting scores $s_v$ have the form $t_v$ on wins and $-e-t_v$ on losses with $t_v$ nonnegative integers. Pairing with $\lambda$ gives~\eqref{eq:lattice}, since the affine part cancels. Necessity uses no modular rank hypothesis. The real lower bound follows from~\eqref{eq:quad}.

For the real optimum set $e=1$, $c=q/d$ and $t_v=0$ for all $v$. Then $s-cbz$ is orthogonal to $\lambda$, hence is the restriction of a rational affine form. For the integral assertion choose $t_v$ as in~\eqref{eq:lattice} and again form $s$. We show that $s-cbz$ is the restriction of an integral affine form.

Indeed, take an integral column $u$ with $\lambda^\tr u=1$ by primitivity. The matrix $[A\ u]$ has full row rank modulo every prime. Thus the gcd of its maximal minors is one. Each square submatrix of full row size gives, by its adjugate padded by zero rows, a right inverse up to its determinant. Taking a B\'ezout combination gives an integer right inverse. For any integral target orthogonal to $\lambda$ the coefficient of $u$ must vanish, proving the assertion.

Suppose the scores on the ties have gap $g\ge e$. Choose a winning tie $v^+$ of minimum score and a losing tie $v^-$ of maximum score. They have the same price under a strictly positive weight vector, so they are incomparable. Choose $j$ with $v^+_j=1$ and $v^-_j=0$. Subtract $(g-e)x_j$ from the score. The winning minimum decreases by exactly $g-e$, since $v^+$ attains the largest possible decrease. The losing maximum is unchanged, since $v^-$ retains its score and no score increases. The new gap is exactly $e$, and only the affine part has changed.

In both constructions translate the minimum winning score on the ties to zero. Add $K(w^0\cdot x-t_0)$ for an integral exposing equation $w^0\cdot x=t_0$. For a sufficiently large integer $K$ all linear coefficients are positive, and all off-level scores are greater than zero or less than $-e$ as prescribed. The gap is exactly $e$. Move the constant into the threshold.
\end{proof}

\head{Why the rank hypothesis holds in our construction}
In the table of \secref{sec:table} the rows of the unimodular matrix are independent over every field. Appending $e_j^\tr$ gives the single affine relation with coefficient $-1$ there. Deleting rows of coefficient zero preserves that relation and cannot create another. In the lift of \secref{sec:lift} the argument for uniqueness of the relation works over every field by~\eqref{eq:iso}, and the ordinary unit survives. Only the rank argument is needed over these fields. Boolean closure is a real affine statement.

For a square the cell equations $\alpha_i+\beta_j=0$ work in every characteristic. In Lemma~\ref{lem:join} the combined product column forces $s\alpha-\beta=0$ on the two multipliers over any field, even if $s$ vanishes there. A unit entry survives on the first side. Complementing columns, deleting constants or redundant copies up to complementation, and adding columns balanced over the integers preserve the rank assertion. The four ties in the two-group construction at $q=2$ also have the property, since the two last-voter bits take all four patterns.

\head{Proof of Theorem~\ref{thm:gate}}
We construct one game admitting both optima, with possibly different representations. By Lemma~\ref{lem:fixed} it suffices to arrange $d=\lfloor q/2\rfloor$. We also give the integer score explicitly.

For $q>2$ use the circuit of \secref{sec:targets}, retaining the information from all joins. The even part has two affine bits agreeing precisely on the positive vertices. This holds initially by Proposition~\ref{prop:lift} and is preserved as in Lemma~\ref{lem:even}. For odd $q$ the last join appends a square of order three at a unit product, by our choice of $o$. This description can also be arranged for bounded $q$. Use Lemma~\ref{lem:even} for even $q$, the square alone for $q=3$, and a join of length $q-3$ and the square at a unit product for odd $q\ge5$.

We construct affine bits $b,z,u$ on the circuit. On the even part take the two agreement bits for $b,z$ and set $u=0$. On the square of order three, transpose if necessary so the positive vertices are rows. Take the three cells of its first row as $b,z,u$. The choices combine to affine bits by the join lemma. For $c=2$ in the even case and $c=3$ in the odd case, the expression
\begin{equation}\label{eq:tiepoly}
                         c b z-b-z-u
\end{equation}
is nonnegative exactly at the positive vertices. Indeed, in the even part the patterns $00$ and $11$ give scores $0$ and $c-2$, and both other patterns give $-1$. On the final square the rows give $111$ or $000$, each with score zero when $c=3$. Each column has a single one, of score $-1$. Every bit used is nonconstant, omitting $u$ for even $q$.

On the even part, balancing the two bits and the constant gives equal absolute mass to the four patterns. Thus this part contributes half its length to $\Delta_V(b,z)$. The last board, when present, contributes one, since its six multiplicities are all one. Consequently $\Delta_V(b,z)=\lfloor q/2\rfloor$. A merely odd attachment of absolute value $u'>1$ would give $(q-u')/2$ instead, explaining the need for a unit.

Project and expose the circuit as in \secref{sec:padding}. Adjoin the two or three bits as coordinates, in their specified orientations, by the positive extension in \secref{sec:id}. Copies of existing coordinates are allowed here. Pad to $N$ by duplicating nonconstant columns. These changes cost at most three coordinates before padding, within the slack in \secref{sec:padding}. After clearing denominators let $w^0\cdot x=t_0$ be a positive integral exposing equation. Use the test
\[
                  (c+1)(w^0\cdot x-t_0)+c b z-b-z-u\ge0 .
\]
On every Boolean input the absolute value of~\eqref{eq:tiepoly} is at most $c$, so it decides the outcome only on the exposed level. All linear coefficients remain positive since each is at least $(c+1)-1$. This gives precisely the game of Lemma~\ref{lem:expose}.

For $q=2$ use the two groups of \secref{sec:padding}, with $b,z$ the last voter in each group. Choose the winning diagonal to be $b=z$. The same test with $c=2$ and $u=0$ applies to the given integer weights, and $\Delta_V(b,z)=1$.

\head{Simultaneous identification requirement}
Suppose $N\le H(q)-2$, so $q>2$ for large $N$. The required two or three bits are mutually distinct. Whenever one is already a column, use that column. If $q^2>N-3$, use the construction with $k$ additional squares from \secref{sec:id}, with $k=\lceil\log_2(N+1)\rceil$. Since $N<q^2+3$ we still have $k=O(X\log X)$ and $a_0>k$. The total extra cost, including the prescribed bits, is $O(\log N)$ and fits by~\eqref{eq:nslack}. The affine bits from unions of squares then fill the remaining positions without duplication.

If $q^2\le N-3$, start with the square of order $q$. Pair off positive vertices and separately pair off negative vertices, reserving three of each sign first if $q$ is odd. Assign patterns $00,11$ to each positive pair and $01,10$ to each negative pair. Set $u=0$ there. On the reserved positives use $111,000,000$ and on the reserved negatives use $100,010,001$. Each bit is balanced, hence affine, and~\eqref{eq:tiepoly} has the requisite signs. Include the required bits first, then fill to $N$ as in \secref{sec:id}. Again $\Delta_V(b,z)=\lfloor q/2\rfloor$. In each construction the integer test realizes the exposed game, and Lemma~\ref{lem:fixed} attains the stated ratio on the same game. This proves Theorem~\ref{thm:gate}.\hfill$\square$

\begin{example}[A shortest trade of length five]\label{ex:five}
Take quota $87$ and the ten weights $(28,40,52,5,18,\allowbreak 1,31,2,14,8)$. Encode a point by $\sum_{i=1}^{10}2^{i-1}x_i$. The entire quota layer and the signs defining the winners are given by
\begin{center}
\begin{tabular}{@{}lrrrrrrrrr@{}}
\toprule
Point & 51 & 922 & 141 & 873 & 450 & 267 & 436 & 721 & 746\\
$\lambda$ & 1 & 1 & 1 & 1 & 1 & $-2$ & $-1$ & $-1$ & $-1$\\
\bottomrule
\end{tabular}
\end{center}
For a short check, the first and last five weights each give 32 distinct subset sums. The first five can contribute $33,40,45,46,\allowbreak 63,70,73,85,86$ to a tie, and no other sums. The displayed vector balances each column. The first eight rows restricted to the constant column and columns $1,2,3,4,5,7,8$ have determinant one. Hence the relation is unique and the shortest length is five. All ten columns are distinct and nonconstant, so every identification and every single fixing gives a threshold function.

Of the 45 variable pairs, 22, 17 and 6 have $|d|=0,1,2$, respectively, in Lemma~\ref{lem:fixed}. For example $x_2x_5$ selects exactly the first two rows. The least integer coefficient magnitude for this pair is three, and the optimal ratio is $5/2$. No single integer representation attains both, since equality in the ratio requires $5\mid c$. The verification files give two explicit sets of weights for this pair. The ten-voter construction is independent of the computational lower bound in \appref{sec:five}.
\end{example}

\begin{example}[Two obstructions to rounding]\label{ex:obstruction}
Both conditions for the ceiling formula in Lemma~\ref{lem:fixed} matter. Take two disjoint $h\times h$ squares, $h\ge3$. Write $P_{ji},N_{ji}$ for row $i$ and column $i$ of square $j$, with signs $+,-$. Fix $1\le u,v<h$ and let $I_a(k)$ be the cyclic interval of $a$ indices starting at $k$ modulo $h$. Add $2h$ coordinates with supports
\begin{align*}
 A_k&=\{P_{1i}:i\in I_u(k)\}\cup\{N_{2i}:i\in I_v(k)\},\\
 C_k&=\{N_{1i}:i\in I_u(k)\}\cup\{P_{2i}:i\in I_v(k)\}.
\end{align*}
A relation on the original cells has multipliers $\alpha,\beta$ on the two squares. The new columns impose $u\alpha-v\beta=0$. With $g=\gcd(u,v)$ this gives primitive multipliers $v/g,u/g$ and length $q=h(u+v)/g$. The rank drops modulo precisely the primes dividing $g$.

In a Boolean affine combination, the two cell arrays have total weight $h$. Each is of the form $a_i+b_j$ and consists of whole rows or whole columns, as in \secref{sec:targets}. The cells therefore select one listed point. After subtracting it, the change on all $A_k$ is the same, and on all $C_k$ the opposite. One of the two lists contains both a zero and a one at the selected point, so the change vanishes. This proves closure. Give individual cells of the two squares weights $h+v,h+u$, respectively, and each new coordinate weight $h$. All points have weight $h(h+u+v)$, so a generic perturbation gives positive exposure.

Take $b,z$ to be two cells in the same row of square 1. Then $d=v/g$. For a positive integral gap $e$, an integer coefficient $c$ is attainable exactly when
\begin{equation}\label{eq:family}
                          c\ge he+u\lceil he/v\rceil .
\end{equation}
Indeed the unweighted row-minus-column score sums on the squares have the form $c-uk,vk$ for an integer $k$, and each must be at least $he$. Conversely set $k=\lceil he/v\rceil$. Give the wins score zero and the losses $-e$, then raise one winning score per square to make those sums $c-uk,vk$. The gap stays $e$. Subtract $cbz+kC_1$ from the target scores, viewing $C_1$ as an indicator. The residual has equal row and column totals on each square. Realize these margins by integral cell weights, filling only the last row and last column. Restore the two terms and use the exposing equation as in Lemma~\ref{lem:fixed}.

For $u=v=h-1$ all multiplicities are one. The best real ratio is $2h$, but the least integral coefficient is $3h-2$. For $(h,u,v)=(4,2,3)$ the rank condition holds, yet $q=20$, $d=3$ and the least integer coefficient is eight. At $c=7$ and $e=1$ the slack $cd-qe=1$ is not a sum of twos and threes.
\end{example}

\section{Two budget tests with a single veto}\label{sec:shared}

The construction in \secref{sec:gate} controls the coefficient of one quadratic term. We next require that deleting the term change the value at exactly one input. A natural formulation uses a common price vector for two nested families. In Theorem~\ref{thm:main}, fixing any voter to zero or one gives two nested threshold functions. A single nonnegative price vector for the other voters, with a separate threshold for each function, would make the original game weighted. Indeed, choose the lower threshold for the larger winning family and take the difference of the thresholds as the weight of the fixed voter, as in Gowda and Vrudhula~\cite[Lemma~1]{gv}.

Fix positive integers $p,w_1,\ldots,w_m$ with $p\ge4$. Consider $m$ ordinary actions of costs $w_i$ and a special action of cost $p-1$ that also removes one option. Let $x\in\B^m$ and $b\in\B$ record the selected actions. The following two indicators specify whether two further options are available,
\begin{equation}\label{eq:options}
     F(x,b)=\one_{\{b=0,\ w\cdot x\le p\}},\qquad
     G(x,b)=\one_{\{w\cdot x+(p-1)b\le 2p-1\}} .
\end{equation}
Thus $F\le G$. The special action vetoes $F$. All $2^{m+1}$ inputs are part of the model.

A comparison consists of an available and an unavailable input for the same option. A common additive representation would assign the former strictly smaller cost. A \emph{cancellation} is a nonempty list of comparisons in which each action occurs equally often on the two sides. Its length counts comparisons.

Equivalently, assign each input the grade $2-F-G$. Since $F\le G$, a strict increase in grade is exactly the loss of at least one option. A cancellation of length $j$ therefore gives a failure of grade trade robustness with $j$ comparisons in the sense of Freixas and Zwicker~\cite[Definition~4.5 of the author version]{fz}. Conversely, for each strict comparison choose any option lost. The same $j$ comparisons then witness a cancellation. Here the question is which first lengths occur under the price and veto restrictions.

With a selector $z$ choosing $F$ at one and $G$ at zero, the game declaring unavailability to be a win is
\begin{equation}\label{eq:selector}
           w\cdot x+(p-1)(b+z)+2bz>2p-1 .
\end{equation}
Its trade lengths equal the cancellation lengths. Attach the same selector value to both sides of a comparison. Conversely, balance of $z$ in a trade allows pairing the two lists within each value of $z$.

\begin{theorem}[One veto]\label{thm:veto}
For all sufficiently large $N$, every even integer $q$ in~\eqref{eq:range} is the shortest cancellation length for~\eqref{eq:options} on $N=m+1$ actions, even under
\begin{equation}\label{eq:prices}
                     \sum_i w_i=3p,\qquad 2\le w_i\le p-2.
\end{equation}
The set of lengths can be exactly $q\pos$. The game~\eqref{eq:selector} is complete and deleting its quadratic term changes the outcome at exactly one input.
\end{theorem}

Both options separately admit a price representation. For $F$ one can charge $p+1$ for the special action. Deleting $2bz$ from~\eqref{eq:selector} changes the verdict only at $(x,b,z)=(0,1,1)$ since the ordinary costs are at least two. Ordering the ordinary actions by price and placing the two special bits above them proves completeness. It remains to establish the length claim.

\subsection{A price level and its denominator}

Let $M$ have as rows all incidence vectors of ordinary subsets of price $p$. The subsets of price $2p$ are exactly their complements.

\begin{lemma}\label{lem:denom}
Under~\eqref{eq:prices}, for any integer $k\ge1$, a cancellation of length $2k$ exists exactly when there is a nonnegative integer vector $r$ with $M^\tr r=k\one$. No odd length is possible. In particular, if $M^\tr y=\one$ has a unique real solution $y>0$ with least common denominator $D$, then the possible lengths are precisely $2D\pos$.
\end{lemma}
\begin{proof}
For this argument only, give $b$ price $p$ instead of $p-1$. No available input is more expensive than an unavailable input for the same option. Thus every comparison in a cancellation has equal prices on its two sides. With $v_i$ denoting rows of $M$, the complete list of ties is
\[
\begin{array}{c|ccc}
   &\text{available}&\text{unavailable}&\text{common price}\\ \hline
  F &(v_i,0)&(0,1)&p\\
  G &(v_j,1)&(\one-v_l,0)&2p .
\end{array}
\]
For $G$ an available input with $b=1$ has ordinary cost at most $p$. An unavailable input with $b=0$ has ordinary cost at least $2p$ by integrality. After repricing, a tie requires both bounds to be attained. No tie occurs within a fixed value of $b$, or in the opposite direction. The displayed list may be empty.

Balancing $b$ forces $k$ comparisons of each kind. Counting rows across the three slots $i,j,l$ gives $M^\tr r=k\one$. Conversely any such $r$ has sum $3k$, by multiplication by $w$. Distribute these occurrences arbitrarily into the three slots with $k$ per slot. The two lists then balance. Under uniqueness, $r=ky$ is integral exactly when $D$ divides $k$.
\end{proof}

\subsection{Converting both parities of the denominator}\label{sec:both}

Prajapati~\cite[Theorem~5.2]{praj} prescribes the denominator of a nonnegative solution for a nonsingular binary matrix. A family with unique positive balancing weights is called a minimal balanced collection~\cite[Sections~2--3]{mbc}. Here the matrix can be rectangular. Its rows must exhaust one price level, and the solution must be unique, strictly positive and have total three.

For $D=q/2\ge2$ use the length-$D$ circuit described in \secref{sec:gate}, before adding the extra bits or removing any columns. For $D=2$ use the square of order two. Complement coordinates as needed to expose it by $w^0\cdot v=t$ with $w^0>0$. For the board of order two apply the second part of Lemma~\ref{lem:expose} to obtain the exposing equation. Write $\mu_v$ for the circuit coefficients.

\head{Classes of rows}
Partition the circuit into its even part, if present, and its final board of order three, if present. Call these groups $g$. In the even group the two affine bits from Proposition~\ref{prop:lift} or Lemma~\ref{lem:even} agree exactly at the positive coefficients. The joins preserve this property. Use the patterns $00,11$ as two positive classes, and $01,10$ as two negative classes. Balancing both bits and the constant gives all four classes the same absolute coefficient sum. In the board group use one class per vertex, three of each sign. The absolute coefficients there are equal.

Denote the positive and negative classes in group $g$ by $P_{gi},N_{gi}$, $1\le i\le r_g$, where $r_g$ equals two or three. Let $m_g>0$ be the common absolute mass of one class. Then $r_*=\sum_g r_g\le5$ and $\sum_g r_gm_g=D$. There is an affine map $A$ on the circuit that identifies the class, constant on each class and distinct between any two, with
\begin{equation}\label{eq:class}
                        \sum_i A(P_{gi})=\sum_i A(N_{gi}) .
\end{equation}
Use the group marker, the two bits extended by zero, and the nine board cells extended by zero, omitting absent parts. The two positive bit patterns sum to the same vector as the negative patterns. The sum of all row indicators of the board equals the sum of all column indicators. These readings remain affine after coordinate complements.

\head{The proposed rows of $M$}
Keep $v$ on positive rows and use $\one-v$ on negative rows. Call these coordinates the original coordinates. Add a new row $d_{gi}$ with all original coordinates zero for each pair $(g,i)$. Let $P,N_-,E$ denote the sets of all positive, negative and new rows. Add their three indicator columns. For each class $C_{gi}$, meaning either $P_{gi}$ or $N_{gi}$, add the two columns
\begin{equation}\label{eq:links}
          \one_{C_{gi}}+\one_E-\one_{\{d_{gj}\}},\qquad
               j=i,\ i+1\pmod{r_g},
\end{equation}
where indices run from 1 to $r_g$. All $3+4r_*$ added columns are binary.

Give each old row weight $|\mu_v|/D$ and each $d_{gi}$ weight $m_g/D$. These numbers solve $M^\tr y=\one$ for the proposed list. The claim follows from signed balance on the original coordinates and equal class masses on the new columns. Conversely the three indicator columns force total one on each row type. Undoing the negative complements and negating their coefficients gives a relation on the old circuit, fixed uniquely by its positive total. The columns with $j=i$ then determine all the new coefficients. The solution has least denominator $D$ by primitivity of $\mu$.

\head{No other Boolean point lies in the affine hull}
In a real affine combination giving a Boolean point let $a_{gi},b_{gi}$ denote the coefficient sums on the positive and negative classes, and $e_{gi}$ the coefficient on $d_{gi}$. Exactly one of the three type indicators is set.

Suppose the positive type is selected. For each offset separately the negative columns of~\eqref{eq:links} have sum zero, so they all vanish. Hence $b_{gi}=e_{gi}=e_{g,i+1}=c_g$ within each group. The positive columns for the first offset give bits $a_{gi}-e_{gi}$ summing to one, selecting a single positive class. The original coordinates form an affine combination of the old circuit with the coefficients on negative rows negated, since the negative total was zero. They give an old vertex by closure. Its image under $A$ equals the selected class value, because the common contributions $c_g$ cancel by~\eqref{eq:class}. The second offset agrees as well. This is precisely the proposed row of that vertex. If the negative type is selected, complement the original coordinates and interchange the two signs in this argument.

For a selection of the new type, both old totals are zero. The original coordinates have dot product zero with $w^0$, so positivity forces them to vanish. Negating the negative coefficients gives a relation with positive-class total zero, forcing every old coefficient to vanish by uniqueness. The entries in~\eqref{eq:links} now read $1-e_{gj}$. They force the affine combination to be a single new row.

\head{Prices realizing exactly the proposed level}
Give the original coordinates prices $w^0$ and every column of~\eqref{eq:links} price one. The three types then cost $t+2$, $\sum_i w^0_i-t+2$, and $4(r_*-1)$ respectively. Assign positive prices to the three type indicators to equalize all three totals at a larger value. After rescaling we have a positive solution of $M w=\one$.

If a Boolean row $u$ satisfied $u\cdot w=1$ for every solution, it would annihilate $\ker M$ and hence be a linear combination of rows of $M$. Evaluation at one solution makes the coefficients sum to one. The affine-hull argument excludes this for every unlisted $u$. Avoiding finitely many proper hyperplanes in the rational solution space therefore gives positive rational prices with exactly the proposed level. The total price is three, since $M^\tr y=\one$ and $\sum y_i=3$. Every item occurs in some row and each row contains at least two items, so each individual price is strictly below one. Clear denominators to obtain integral prices between $1$ and $P-1$ at an integral quota $P\ge2$. Doubling all prices and the quota gives~\eqref{eq:prices}. Lemma~\ref{lem:denom} proves the minimum $2D$.

The conversion uses at most 23 additional ordinary actions and one special action. Duplicate coordinates of the old circuit before conversion to reach an exact larger dimension. This preserves the group readings as well as closure and the relation. Reapply the price construction afterwards. The constant increase in dimension is absorbed by the slack in \secref{sec:padding}, using~\eqref{eq:dimension} for $D$. For bounded $D\ge2$, the finite circuits of \secref{sec:gate}, including the order-two square for $D=2$, suffice before duplication. For $q=2$ partition the ordinary actions into three groups of at least two, choosing integer prices at least two in each group summing to the same sufficiently large $p$. The three groups give $M^\tr r=\one$ by taking them once each, and hence all positive even lengths. This proves Theorem~\ref{thm:veto}.\hfill$\square$

\section{Discussion}\label{sec:discussion}

Two costs control the error. A gap of $O(R^\theta)$ below a desired Hadamard order $R$ gives a shortfall $O(X^{(1+\theta)/2})$ in the binary dimension, with an extra factor $\log X$ in the dimension spent on the quotient in~\eqref{eq:room}. The other cost is the number of matchings and switches. The interval in \appref{sec:orders} suffices for the error in Theorem~\ref{thm:main}. The shorter intervals of Kolpakov~\cite{kol} and Young~\cite{young} leave the cost of the tests unchanged.

For comparison, older estimates already give the same first two terms. The bound $O(R^{1/6})$ due to Livinskyi, as derived in Brent, Osborn and Smith~\cite[(17)]{bos}, gives $\rho(q)\le X+O(X^{7/12}\log X)$ and a uniform logarithmic loss $O(N^{7/12}(\log N)^2)$ in the prescription theorem. Alternatively the prime interval theorem of Baker, Harman and Pintz~\cite{bhp} gives $\theta=21/40$. Take an odd prime just below $R/2-1$ and use the Paley constructions of order $2(p+1)$, doubling the first construction when $p\equiv3\pmod4$~\cite{brent}. The resulting exponent is $61/80$ with the same logarithmic factors. The rest of the construction is unchanged.

Can one reduce the overhead of the tests to $\sqrt n$ times a power of $\log n$? By \secref{sec:recognition} it would suffice to give the $r\times r$ rook graph a $2$-ranking with $O(r(\log r)^a)$ ranks for fixed $a$. A global ranking of the regular cells alone still requires at least $r\sum_{i=1}^r1/i-r-1$ ranks. Give each omitted cell a new, higher rank and apply the lower bound of Almeter et al.~\cite[Section~3]{almeter}. This limits that particular method of elimination. A different question is how far the finite lower endpoints for identification can be reduced for fixed $q$.

\head{Constructing a game from its target}
For the promised inputs of Theorem~\ref{thm:main} the proof gives a deterministic construction in time polynomial in $N$. Output the exposing weights and quota, together with the at most $N+2$ tie labels. Use the two-group example for $q=2$ and a square with duplication for $3\le q\le\sqrt N$. Otherwise $q$ tends to infinity uniformly. To avoid real arithmetic, find the largest integer $s\le N$ with $s^s\le 4^s q^2$. This is $\lfloor X\rfloor$. Use $Y=s-\lceil\sqrt s\rceil$ and $R=\lfloor\sqrt Y\rfloor-1$ in \secref{sec:table}. These changes of bounded size preserve~\eqref{eq:room}. All roundings in \appref{sec:orders} and in the digit coloring use integer comparisons. The packets can be formed explicitly in polynomial time, since their widths and lengths never exceed the final order and the recursion uses polynomially many operations.

The lists, switches, shift equations and joins have polynomial size, and $\log q=O(N\log N)$. All needed linear systems, including the one for rounding, admit exact rational solutions of polynomial bit size by the minor bounds. At any intermediate join one can compute new exposing weights directly from the current Boolean table by Lemma~\ref{lem:expose}, so their bit lengths do not compound. After duplicating columns, split the positive weights and clear denominators. Adding a sufficiently large multiple of this positive equation to a new radix equation preserves the orientations. A multiplier exceeding the sum of the absolute radix coefficients suffices. This gives $O(N^2\log N)$ bits per final weight.

\head{Length versus support}
The proof of~\eqref{eq:det} gives every nonweighted game some certificate using at most $N+2$ distinct coalitions and $O(N\log N)$ bits per multiplicity. For the closed circuits constructed here the same statement holds for a shortest certificate, since every trade is a multiple of one primitive relation. The argument for arbitrary games minimizes support and need not minimize length.

\subsection{Minimal sign sequences in a box}\label{sec:box}

Buchin, Matou\v{s}ek, Moser and P\'alv\"olgyi~\cite{box} call a sequence of at least two vectors in $[-1,1]^d$ minimal if its sum lies in the box but the sum of every proper subsequence of at least two terms lies outside it. Write $\tau(d)$ for the maximum length and $\tau_{\pm1}(d)$ for the maximum when all terms belong to $S_d=\{-1,1\}^d$. For powers of two they obtained lower bounds $(cd)^{d/2}$ for unrestricted vectors and $(cd)^{d/4}$ for sign vectors~\cite[Theorems~1.2 and~1.3]{box}, with positive absolute constants.

\begin{corollary}[Sign sequences]\label{cor:box}
For every sufficiently large $d$, every odd integer
\[
             3\le t\le 2\exp\bigl(\Phi(d-1)-E_C(d-1)\bigr)-1
\]
is the length of a minimal sign sequence. No even length greater than two is possible. In particular,
\[
 \tfrac12 d\log d-d\log 2-o(d)
 \ \le\ \log\tau_{\pm1}(d)
 \ \le\ \tfrac12 d\log d-\tfrac12 d\log 2+O(\log d).
\]
The lower bound also holds for $\log\tau(d)$ in every sufficiently large dimension.
\end{corollary}
\begin{proof}
For a Boolean function on $d-1$ inputs, select $(1,2x-\one)$ for each win and its negative for each loss, as in the selector correspondence of Blanco~\cite[Lemma~1]{blanco}. Exactly one of each pair of antipodes is selected. A zero sum of $2q$ selected vectors is a trade of length $q$, since the first coordinate balances the two sides.

Take a shortest trade and delete any one term from its zero sum. The remaining $2q-1$ terms sum to a sign vector. Suppose a proper subsequence of $m\ge2$ of them has sum $v$ in the box. For even $m$ we have $v=0$, contradicting minimality of $q$. For odd $m$ we have $v\in S_d$ and $3\le m\le2q-3$. If $-v$ is selected, append it to the subsequence. Otherwise append $v$ to its complement in the original $2q$ terms. In either case we obtain a shorter nonempty zero sum of selected vectors, where repetitions are allowed. This proves minimality. Now apply Theorem~\ref{thm:main} with $q=(t+1)/2$ and $N=d-1$. An even sequence summing into the box has sum zero, so deleting a term rules out minimality for every even length above two.

The largest odd integer in the interval has logarithm $\Phi(d)-o(d)$, since $\Phi(d)-\Phi(d-1)=O(\log d)$ and $E_C(d-1)=o(d)$. Also $\tau(d)\ge\tau_{\pm1}(d)$. For the upper bound, append the negative total to a minimal sign sequence of odd length. The resulting zero sum is irreducible, since any nonempty proper zero sum or its complement would be a zero sum among the original terms, whose total is nonzero. The Davenport constant $\operatorname{Dav}(S_d)$ is the maximum length of such an irreducible zero sum. For large $d$ we thus have
\[
 \tau_{\pm1}(d)+1\le\operatorname{Dav}(S_d)
 \le (2^{\lfloor d/2\rfloor}+2^{\lceil d/2\rceil})
          \frac{(d+1)^{(d+1)/2}}{2^{d-1}},
\]
where the second inequality is due to Kuhlmann, Oertel and Wengiel~\cite[Theorem~1.1]{kow}. Taking logarithms proves the claim.
\end{proof}

\head{Comparison with irreducible zero sums}
The same theorem of Kuhlmann, Oertel and Wengiel gives $\log\operatorname{Dav}(S_d)\ge\Phi(d)-o(d)$ in all sufficiently large dimensions. Corollary~\ref{cor:box} attains these two lower-bound terms under box minimality and prescribes every odd length in the indicated interval.

To see why deletion alone need not give this strengthening, consider the sign matrices $M=[A\mid b]$ in~\cite[Section~3.1, p.~10]{kow} in Hadamard dimension $h$. Their surjectivity and concentration estimates give a joint event of probability bounded away from zero on which the column lattice has index $2^{h-1}$ and $\|A-\mathbb E A\|_{2\to2}=o(\sqrt h)$. The mean $\mathbb E A$ has least singular value $(1-o(1))\sqrt h$, so every entry of $A^{-1}$ has magnitude below $1/2$ for large $h$. Orient the columns so that the primitive kernel vector $c$ is nonnegative, with $c_{h+1}>0$. These properties of the lattice and inverse persist.

Fix a column $j$ of $A$. Since $\sum_i A_{ij}(A^{-1})_{ji}=1$, at least three summands are positive. Flipping entry $i$ of this column for any such summand gives a sign vector $v$ with
\[
            \|A^{-1}v\|_\infty=\|e_j-2A_{ij}A^{-1}e_i\|_\infty<1 .
\]
Thus $v$ is no signed column of $A$, and we may avoid $\pm b$ as well. The column lattice lies in the lattice of vectors with all coordinates congruent modulo two. Their indices agree, so $Mx=v$ has an integral solution. Add a multiple of $c$ so that $\alpha=x_{h+1}/c_{h+1}\in[0,1)$. Then $x_i=(A^{-1}v)_i+\alpha c_i$ for $i\le h$, whence integrality gives $0\le x\le c$. The two parts $x,c-x$ sum to $v,-v$, respectively, and each has at least three terms. After any deletion one part remains intact and violates box minimality. Duplicating a coordinate as in~\cite{kow} preserves this obstruction.

\appendix

\section{An elementary proof of the leading term}\label{sec:short}

We give an independent construction proving
\begin{equation}\label{eq:elementary}
          \log f(N)\ge \tfrac N2(\log N-\log\log N)-O(N).
\end{equation}
Only \secref{sec:expose} is needed. The first step forces a large ratio of two entries of an integer dependence. The second reuses a list of indices across many copies, so the cost of eliminating unwanted Boolean points is small compared with the dimension.

\head{One extra point}
Let $h\ge8$ be a power of two, $m=h-1$, $t=h/4$ and $\ell=2m$. Index an $m\times m$ binary matrix $C$ by the nonzero vectors in $\F_2^{\log_2 h}$. Take $C_{ij}$ to be the scalar product over $\F_2$, read as a bit. A nonzero linear form is balanced and distinct nonzero forms are independent. Over the reals this gives
\[
          C^\tr C=t(I+J),\qquad C\one=C^\tr\one=2t\one.
\]
Choose any ordering of these indices and write $e_0=e_m$. Take the following $\ell+1$ points $p_i$ of weight $2t+1$ in $\B^\ell$,
\[
  A_i=(Ce_i,e_{i-1}),\qquad B_j=(e_j,C^\tr e_j)
         \quad(1\le i,j\le m),\qquad A'_m=(Ce_m,e_m).
\]
We calculate their unique primitive linear dependence $u$. The common weight makes the coefficients sum to zero. Denote the coefficients on the $A$'s by $x$, combining $A_m,A'_m$ in $x_m$, and those on the $B$'s by $y$. The first half gives $y=-Cx$. Summing shows that $\sum_i x_i=\sum_j y_j=0$, since $2t\ne1$. Thus $C^\tr y=-tx$.

The first $m-2$ equations of the second half give $x_{i+1}=t x_i$. With $x_1=1$ we obtain
\[
   x_i=t^{i-1}\quad(i<m),\qquad
   x_m=-S_0,\qquad S_0=(R-1)/(t-1),\qquad R=t^{m-1}.
\]
The next equation gives $u_{A_m}=t x_{m-1}=R$, leaving $u_{A'_m}=-S_0-R$. The last equation follows by summing. This verifies the dependence and shows uniqueness up to scaling. In particular $u_{\mathsf L}=1$ and $u_{\mathsf H}=R$ for ${\mathsf L}=A_1$, ${\mathsf H}=A_m$. Every $y_j$ is nonzero. If $C_{jm}=0$ the sum defining $-y_j$ is positive. If $C_{jm}=1$ then $y_j$ is the sum of the earlier $x_i$ at positions omitted by row $j$. Each earlier position is omitted in exactly $t$ rows meeting column $m$. Hence the positive mass of $u$ is
\begin{equation}\label{eq:massblock}
                      T_0=R+(t+1)S_0 .
\end{equation}

\head{Sharing the index columns}
Use $k\ge2$ ordinary blocks numbered $1,\ldots,k$, plus one extra block of each parity. Write $I_p$ for the blocks of parity $p$, including its extra block. Give each block $j$ a bit $b_j$ and a vector $y_j\in\B^\ell$. For each parity use one shared vector of $\ell+1$ index bits $a_{pi}$. Impose
\begin{align*}
     \sum_j b_j&=1,& \one^\tr y_j&=(2t+1)b_j,\\
     \sum_i a_{pi}&=\sum_{j\in I_p}b_j,&
     \sum_{j\in I_p} y_j&=\sum_i a_{pi}p_i\qquad(p=0,1).
\end{align*}
Exactly one block and one index of its parity are active. Inactive vectors vanish and the selected vector equals the selected point. Thus the solutions are precisely the pairs $(j,i)$.

For each $1\le j<k$ put $p=j\bmod 2$. Apply~\eqref{eq:product} with
\[
               X=b_j+b_{j+1},\qquad Y=a_{p,{\mathsf H}}+a_{1-p,{\mathsf L}}.
\]
Each pair still has a unique completion. The new product column selects exactly $(j,{\mathsf H})$ and $(j+1,{\mathsf L})$. The use of two parities excludes $(j,{\mathsf L})$ and $(j+1,{\mathsf H})$. The whole list is closed since it is exactly the Boolean solution set of affine equations. It has $(k+2)(\ell+1)$ points in
\[
                  N_0=(k+4)(\ell+1)+4(k-1)=k(\ell+5)+4\ell
\]
coordinates.

In any relation the vector columns in block $j$ force the coefficients there to equal $\gamma_j u$ for a scalar $\gamma_j$. These already balance the block markers. The product columns require $\gamma_{j+1}=-R\gamma_j$ on ordinary blocks. The shared indices require $\sum_{j\in I_p}\gamma_j=0$, determining the two extra coefficients. These conditions suffice. Ordinary multipliers of the same parity have the same sign, so neither extra multiplier vanishes. Putting $\gamma_1=1$ gives a primitive dependence because $u_{\mathsf L}=1$. By Lemma~\ref{lem:expose} we obtain a game with
\begin{equation}\label{eq:chain}
                \tau(g)=2T_0\sum_{j=0}^{k-1}R^j .
\end{equation}
Indeed, the two extra blocks together contribute the same mass as the ordinary blocks.

For a given large $N$ take the largest power of two $h\le N/(2\log N)$ and $k=\lfloor(N-4\ell)/(\ell+5)\rfloor$. Then $N_0\le N$, $\ell=\Theta(N/\log N)$ and $k\ell=N-O(N/\log N)$. Unused voters may be ignored, since projecting any trade onto the active voters preserves its length. Now $\log R=(\ell/2)\log\ell-O(\ell)$ and $T_0\ge R$. Substitution in~\eqref{eq:chain} proves~\eqref{eq:elementary}.

\section{Finite checks}\label{sec:checks}

The main results through \secref{sec:discussion} do not depend on a computation. The supplementary programs use exact arithmetic. The file \texttt{README.md} in the \texttt{anc} directory gives the commands for the verification of \appref{sec:five} and for the full suite. The file \texttt{SUPPLEMENT.md} describes the data and the scope of each check. We specify the inputs to the main checks to distinguish exhaustive tests from calculations restricted to the listed rows.

\head{Scalar games}
The files \texttt{game92.json} and \texttt{game94.json} give positive integer weights, a quota, signed counts at equality and a radix for the enumeration. The following descriptions use geometric coordinates, up to complements as in Lemma~\ref{lem:expose}. The supplement specifies the flips and verifies the correspondence by decoding each signed radix digit. The second game uses~\eqref{eq:chain} with $h=8$, $k=2$. The first uses the points of \appref{sec:short} with $h=16$ and only two copies. Its equations on $3\ell+2=92$ bits are
\[
     \sum_i a_i=1,\qquad x+y=\sum_i a_i p_i,\qquad
     \one^\tr x=(2t+1)b.
\]
They select $(x,y)=(p_i,0)$ or $(0,p_i)$ for each index $i$. The two sets of coefficients must be opposite by balance of $a_i$, giving length $2T_0$.

The check starts from the scalar weights, without using these equations. Assign each item to the position of its least significant nonzero digit. In increasing digit order, retain every subset of the current group whose cost agrees with the residual quota modulo the radix and does not exceed it. Subtract and divide by the radix. Later groups have zero current digit, so this enumerates all ties. The check verifies the signed relation, coprimality and rank of the rows $(1,x)$ modulo $1009$. A modular rank of one less than the number of rows, together with the integral relation, proves the claimed real rank.
\begin{center}
\begin{tabular}{@{}rrrrrr@{}}
\toprule
Voters & Quota bits & Ties & Rank & Peak states & Minimum length\\
\midrule
92 & 200 & 62 & 61 & 15,872 & 1,431,655,762\\
94 & 197 & 60 & 59 & 120,120 & 32,890\\
\bottomrule
\end{tabular}
\end{center}

\head{The lift and the joins}
For Example~\ref{ex:kernel} the augmented rank is 17. Fixing the initial constant to one leaves 16 free pivot bits in the row space. All $65{,}536$ choices give exactly 18 Boolean points in total.

As a separate test of Proposition~\ref{prop:lift}, take $0,e_1,e_2,e_3,e_4,\one$ in four bits with coefficients $(3,-1,-1,-1,-1,1)$. We check every one of the 64 choices of a subset. Each lift with $k=14$ and $\kappa=4$ has length $13{,}560$ and exactly 872 Boolean points in its affine hull in 1,783 coordinates. For each array we certify rank 871 modulo 1009. Using a minor of that order invertible modulo 1009, the coefficients expressing any Boolean point in the corresponding real row basis have denominators prime to 1009. It suffices to search the modular span. The marker and tags sum to one, and pairs of columns summing to unions of tags and the marker force further zeros. The supplement describes the resulting 13,984 pivot assignments per array.

For the larger arrays the code may retain the initial orientations when placing a block at zero in a join. For these particular blocks every real row combination giving a Boolean output has nonnegative coefficient sum, and sum zero forces zero output. For the lifted block this follows from the marker and tag partition. With sum zero all these bits vanish. Opposite crosses, paired equations and paired observations also sum to zero and vanish in pairs. In either primary copy the lookup equations then hold with $a=0$ and zero readings, forcing $x=0$. The sign column vanishes by the identity for $\theta$ and the crosses to its third copy. For a square the assertion follows from constant weight. The property passes to a join by its marker, the two blocks and~\eqref{eq:product}. It justifies zero padding in these orientations.

\head{Other intersections}
For \secref{sec:id}, we enumerate all inputs at each dimension from $q^2$ to $H(q)$ for one sequence of extensions at $q=2,3$, totaling $2{,}096{,}752$ inputs. At $q=4,5,6$ we enumerate the Boolean intersection of the affine hull at both upper endpoints by the pivot method. The quadratic tests in \secref{sec:gate} are checked against the intended function on every input in four examples with $q=2,3,4,5$, respectively on $6,12,15,21$ voters. This covers $2{,}134{,}080$ inputs. Two more examples with $q=6,7$ use the pivot method and test the signs on the resulting level. For Example~\ref{ex:obstruction} we check the score sums on 143 tables. With $h=3$, $u=v=2$ we also check $(c,e)=(7,1)$ and $(12,2)$ on all $2^{24}$ inputs. For \secref{sec:shared} we use both pivot enumeration and scalar prices for $D=2,3,4,5$. The next example is checked on all $2^{14}$ ordinary subsets.

\begin{example}[Fifteen actions]\label{ex:prices}
Take $p=625$ and the following fourteen ordinary costs. A three-digit string in the first row of each block specifies which of nine subsets, indexed from 0 to 8, contain that action.
\begin{center}
\begin{tabular}{@{}lrrrrrrr@{}}
\toprule
Membership & 036 & 147 & 258 & 012 & 345 & 678 & 057\\
Cost       & 191 & 150 & 139 & 95  & 74  & 53  & 153\\
\midrule
Membership & 138 & 246 & 048 & 237 & 156 & 157 & 568\\
Cost       & 184 & 215 & 186 & 176 & 103 & 93  & 63\\
\bottomrule
\end{tabular}
\end{center}
All nine subsets cost $625$. There are no others of this cost, as can be checked by the coefficient $[z^{625}]\prod_{i=1}^{14}(1+z^{w_i})=9$. The first twelve columns form the point-line incidence matrix $M_0$ of the affine plane of order three, so $M_0M_0^\tr=3I+J$. Thus $M$ has row rank nine. Every column has three ones, making $y=\one/3$ the unique solution. By Lemma~\ref{lem:denom} the minimum is six. The example is independent of the asymptotic construction.
\end{example}

\head{Prescribed lengths}
For $r=4,8,12,16$ we use two tours each, checking determinants, inverse rows, the ordering of the matchings and all right sides of~\eqref{eq:routing}. The two $r=4$ cases have 18 retained words out of $2^{20}$ each. We exhaust both cubes for the recognition step and check rounding for all 4,177 and 3,727 remainders, respectively. For $r=4,8$ we compare lift sizes and masses under different subset choices.

The full check constructs eight arrays, including the following four before projection. In these arrays each original variable has its own advance bound on the length of its doubling list. In Lemma~\ref{lem:shift} one may take $\ell$ to be the sum of these list sizes including duplicates, $h$ their maximum bit width and $J$ any fixed upper bound of at least two on the number of terms in a ternary equation. Only unit coefficients of the address equations vary with the subsets, so these bounds are uniform.
\begin{center}
\begin{tabular}{@{}rrrr@{}}
\toprule
Minimum sought & Coordinates & Listed points & Augmented rank\\
\midrule
$29{,}038{,}595{,}894$ & 62,987 & 27,320 & 27,319\\
$10^{20}$ & 63,743 & 27,656 & 27,655\\
$10^{36}+1$ & 64,387 & 27,938 & 27,937\\
$10^{100}+3$ & 67,339 & 29,254 & 29,253\\
\bottomrule
\end{tabular}
\end{center}
We check balance, mass, primitivity, rank modulo two, the sign test~\eqref{eq:tiepoly}, the product sum $\lfloor q/2\rfloor$ and the class masses. A further check extracts the tags, crosses, equations and observations from the built columns, checks the equation identities by rational elimination and verifies the product columns of the joins. Exclusion of additional Boolean points in the large arrays uses the proof. No exhaustive search over their ambient cubes is claimed.

\section{The minimum dimension at length five}\label{sec:five}

The lower bound in this appendix alone uses a computer.

\begin{theorem}\label{thm:five}
One has $\rho(5)=10$. With identification of any two inputs required to give a threshold function, the feasible dimensions are $10$ through $252$. Requiring the same after any one fixing reduces this interval to $10$ through $250$.
\end{theorem}
\begin{proof}
Example~\ref{ex:five} gives the upper bound ten. Its nine positions admit
\[
           \sum_{j=0}^3\binom3j\left(\binom5j+\binom5{j+2}\right)=112
\]
balanced columns, by splitting on the bit of multiplicity two. Of these, 110 are nonconstant. The positive extension in \secref{sec:id} covers all intermediate dimensions, overlapping the interval supplied by the square from dimension 25 onwards. The upper endpoints follow from~\eqref{eq:cap}.

\head{An antipodal reformulation}
We use the sign form of the self-dual selector correspondence in Blanco~\cite[Lemma~1]{blanco}. The correspondence needs no monotonicity. Suppose a Boolean function on at most nine inputs has shortest length five. For each $x$ select $(1,2x-\one)$ if $x$ wins and its negative if $x$ loses. Exactly one member of each antipodal pair of sign vectors is selected. A zero sum of $2k$ selected vectors, allowing repetitions, is equivalent to a trade of length $k$, since the initial coordinate forces the two counts to agree.

The ten occurrences of a shortest trade now give ten selected rows $p_0,\ldots,p_9$ with sum zero. Their columns are bisections of the ten positions, up to reversal of sign. Keep one column from each class of equal or opposite columns. This reduction is valid even for the initial coordinate. Copying and negating coordinates maps the smaller sign cube linearly into the original one. Pulling the selection back along this map retains exactly one point in each antipodal pair, the given ten selected rows and the exclusion of shorter zero sums.

For any three or five positions the sum of their rows cannot be a sign vector $v$. If $-v$ were selected it would complete the chosen rows to a shorter zero sum. If $v$ were selected it would do the same for the complementary rows. Thus some bisection must put all three, or at least four of the five, on one side. Call this covering the test. There are 120 triples and 126 five-sets up to complementation.

\head{Repeated occurrences}
The tests concern positions and allow equal rows. In fact, if $p_0=p_1$, orient each bisection toward the side containing both positions. Three of the other eight positions lie on this side. For every pair $i,j$ among the eight, the triple test $\{0,i,j\}$ requires some such side to contain both. Each position must therefore lie in at least four of these triples to meet its seven partners. With $d$ bisections we obtain $3d\ge32$, impossible for $d\le10$. The enumeration below works directly with positions and does not require this shortcut.

\head{The finite search}
Encode a sign vector by the sum of $2^i$ over its positive positions, starting at zero. For bisections take the smaller of the two complementary codes. Among the 126 possibilities, two different bisections are \emph{near} if their sides can intersect in four positions, and \emph{far} otherwise. Permuting the ten positions sends any near pair to $(31,47)$ and any far pair to $(31,103)$, by matching the four intersection cells. A single bisection covers just 20 triples and 26 five-set tests, so every cover has at least six members.

\Needspace{14\baselineskip}
For a cover containing a near pair fix $(31,47)$, then a third bisection up to the stabilizer of that pair. The two four-element cells may be permuted internally and exchanged, and the two singleton cells may be exchanged. Acting on the remaining 124 codes gives four possible representatives. If all pairs are far, fix $(31,103)$ and allow only further bisections far from all earlier ones. The program obtains the following counts for covers of size at most ten.
\begin{center}
\begin{tabular}{@{}lrr@{}}
\toprule
Fixed bisections & Size below ten & Size ten\\
\midrule
$31,47,55$ or $31,47,87$ & 0 & 0\\
$31,47,115$ & 0 & 708\\
$31,47,211$ & 0 & 496\\
$31,103$ with all pairs far & 0 & 20,736\\
\bottomrule
\end{tabular}
\end{center}
Counts are per fixed choice. Within each search take an uncovered test and branch on an available bisection covering it. Remove that bisection and all earlier alternatives for the test from future choices in the branch. This partitions the completions by the first alternative they use. In the all-far search also remove the near neighbors. Record any cover as soon as it is complete. Since the search finds none of size below ten, no proper subset of a size-ten cover can stop a branch early. With $k$ slots left, prune if more than $20k$ triples or $26k$ five-set tests remain. For one slot intersect the sets of available choices across the remaining tests.

\head{The near case}
For each cover in the near searches the program exhibits four positions whose signs in each column either split evenly or are all equal, with at most four columns of the latter kind. Let $a$ be the sum of these four rows. In each constant column only one of the other six rows has the same sign as the four. Thus at least two remaining rows $x,y$ have the opposite sign in every such column. Both $x+a/2$ and $y+a/2$ are sign vectors. Each must be selected. For instance, two copies of $-(x+a/2)$, two of $x$ and the four summands of $a$ would sum to zero. But the two forced vectors and the four unused rows now give a zero sum of size six.

\head{The all-far case}
Every cover in the last search is verified to be a restriction, up to permutations and column reversals, of the ten-row array with these twelve columns in order,
\[
        31,\ 103,\ 185,\ 122,\ 174,\ 244,\ 310,\ 348,\ 451,\ 301,\ 361,\ 213 .
\]
Specifically, deleting positions $(10,11)$, $(9,11)$ or $(5,9)$, numbered from zero, suffices. The program generates images of the three lists by mapping ordered pairs of columns to the fixed pair, allowing reversals and all bijections of the corresponding intersection cells. Each accepted image is checked by an actual permutation.

\Needspace{17\baselineskip}
The following seven identities hold on the twelve columns and survive every such restriction. Write $z(u)$ for the sign vector of code $u$, and $p_i$ for the rows of the twelve-column array. Each line means
\[
                  z(u)+\sum_{i\in I}p_i=s z(v),
\]
where a repeated digit in $I$ means a repeated occurrence.
\begin{center}
\begin{tabular}{@{}rcrr@{}}
\toprule
$u$ & $I$ & $s$ & $v$\\
\midrule
349  & 023569 & 1 & 1567\\
1567 & 13479  & 2 & 29\\
29   & 23467  & 2 & 2237\\
2237 & 025689 & 1 & 3746\\
3746 & 389    & 2 & 1664\\
1664 & 014578 & 1 & 1860\\
1860 & 11347  & 2 & 349\\
\bottomrule
\end{tabular}
\end{center}
After restriction, selection of $z(u)$ forces selection of $z(v)$, since otherwise the displayed identity would give a zero sum of $1+|I|+s\le8$ selected vectors. But $z(349)$ and $z(3746)$ are antipodes, and the cycle forces each from the other. This excludes every completion.
\end{proof}

The verifier \texttt{q5\_sign.py} builds all tests, enumerates covers and checks both obstructions without input files. An independent program uses all seven types of triples of bisections as starting choices. The conclusion concerns shortest length exactly five and does not imply $f(9)\le4$.

\section{A supply of Hadamard orders}\label{sec:orders}

The existence bound below is weaker than Kolpakov's Corollary~2~\cite{kol}. Young~\cite[Corollary~1.2]{young} obtains gaps $O(8^{\log^* x})$ even for symmetric Hadamard orders, where $\log^*$ counts binary logarithms down to two. We include an elementary construction at the precision needed in Theorem~\ref{thm:main}. The matrix operations are those of Kolpakov~\cite[Lemmas~4 and~5]{kol}. In his method of matching low bits by multiplication~\cite[Section~4.1]{kol} we match only the square root of the number of bits per step.

\begin{lemma}\label{lem:interval}
For every sufficiently large real $R$ there is a real Hadamard order $r$ with $0\le R-r\le\exp(O(\sqrt{\log R}))$.
\end{lemma}
\begin{proof}
Let $V^*(z)=V(z^{-1})^\tr$. For a power of two $k\ge2$, color $k$ indices equally with two colors $\chi=0,1$. A packet of width $k$ and length $a$ is a real $k$-square polynomial matrix $V=\sum_{i=0}^{a-1}V_i z^i$ with $V^*V=2aI$. In each row and column of each $V_i$ require exactly two nonzero entries, each in $\{-1,1\}$, one in each color of the opposite index. Since $V$ is square, $VV^*=2aI$ also. The order-two Hadamard matrix gives length one. Direct sums allow any larger power-of-two width. A common permutation of rows and columns transports the coloring to any prescribed balanced coloring.

\head{Multiplication}
For packets $A,B$ of the same width and coloring, of lengths $a,b$, form
\[
              A(z^{2b})\operatorname{diag}(z^{b\chi(j)}) B(z).
\]
Its Gram matrix is $4abI$. At exponent $2bi+b\delta+j$ with $0\le i<a$, $\delta\in\{0,1\}$ and $0\le j<b$, the coefficient is $A_iD_\delta B_j$, where $D_\delta$ projects onto color $\delta$. Every row selects just one intermediate index and then a row of $B_j$ up to sign. The same argument starting from a column gives the other support condition. Thus one obtains length $2ab$. In particular one may double any length at fixed width.

\head{Addition}
For $V,W$ of lengths $a,b$ and widths $k,l$, let $C$ be a length-one packet with the width and coloring of $V$. Write $m=2a+b$ and $T^\#=z^{m-1}T^*$. Use
\[
   A=\big(C\operatorname{diag}(z^{(a+b)\chi(j)})V\big)\otimes I_l,\quad
   B=I_k\otimes z^a W,\quad
   U=\begin{pmatrix} A&B\\-B^\#&A^\#\end{pmatrix}.
\]
The two tensor factors commute with each other and each other's adjoints. Thus the off-diagonal block of $U^*U$ is $A^*B-BA^*=0$ and both diagonal blocks equal $(4a+2b)I$. On the first and last $a$ positions only the diagonal blocks occur, with the supports proved in the multiplication step. In between only the other blocks occur. Reversing the coefficients preserves this partition. For the transposed blocks the row condition follows from the original column condition, and conversely. Color the tensor indices by the sum of their colors modulo two, independently of the block. The two signs in each row and column differ in the first color on the outer intervals and in the second inside. The length is $2a+b$ at width $2kl$.

\head{Conversion}
Multiply $V$ on the right by a Walsh matrix of order $k/2$ on each color class, using the direct sum. Each coefficient becomes a full sign matrix $H_i$ and the Gram matrix becomes $akI$. Substitution of a cyclic shift $S$ of order $a$ gives the Hadamard matrix $\sum_i H_i\otimes S^i$. Indeed $S^\tr=S^{-1}$ preserves the Gram identity and the shift powers have disjoint supports filling the entire square.

\head{Matching the low bits}
We claim that every positive $s$-bit integer $h$ has a packet of length $2^e h$ and width $2^w$ with $0\le e\le\lfloor\sqrt s\rfloor$ and $w\le16\sqrt s$. Induct on $s$. Length one starts the induction, and an even $h$ follows by doubling the packet for $h/2$.

For odd $h\ge3$ put $b=\lfloor\sqrt s\rfloor$. Start with $P=1$. For $j=1,\ldots,b-1$ multiply $P$ by $1+2^j$ if it differs from $h$ modulo $2^{j+1}$. For odd $P$ this flips bit $j$ without altering lower bits. At the end $P\equiv h\pmod{2^b}$ and
\[
        \log_2 P\le\sum_{j=1}^{b-1}(j+1)
                  = b(b+1)/2-1<s-1.
\]
Hence $M=(h-P)/2^b$ is positive with at most $s-b$ bits.

Each factor $1+2^j$ is available at width eight by addition from lengths $2^{j-1}$ and 1 at width two. Multiplication costs at most $b$ extra factors of two in length, so doubling gives length $2^bP$ at width eight, including for the empty product. Apply induction to $M$. Its extra exponent is at most $\lfloor\sqrt{s-b}\rfloor\le 2b-1$. Double to length $2^{2b-1}M$ and use addition to get
\[
                 2(2^{2b-1}M)+2^bP=2^bh .
\]
The new width exponent is at most $16\sqrt{s-b}+4\le16\sqrt s$, since $\sqrt{s}-\sqrt{s-b}\ge b/(2\sqrt s)\ge1/4$.

For any $1\le h<2^t$, conversion and ordinary Hadamard doubling therefore give order $2^{\lceil17\sqrt t\rceil}h$. Put $t=\lceil\log_2(R+1)\rceil$, $U=2^{\lceil17\sqrt t\rceil}$ and $h=\lfloor R/U\rfloor$. Since $U=\exp(O(\sqrt{\log R}))=o(R)$, we have $1\le h\le R<2^t$ for all sufficiently large $R$. The order $r=Uh$ then satisfies $0\le R-r<U$.
\end{proof}

\par\needspace{9\baselineskip}
\pdfbookmark[1]{Disclosure on AI Use}{disclosure}
\section*{Disclosure on AI Use}
The author used OpenAI Codex extensively to search the literature, formulate mathematical claims, develop and check proofs, write and test the verification programs, prepare diagrams, and draft and revise the manuscript. Google Gemini and Anthropic Claude provided additional feedback on proofs, computations and exposition. The authors assume responsibility for all content.

\par\needspace{6\baselineskip}\phantomsection
\pdfbookmark[1]{References}{bibliography}

\end{document}